\documentclass[11pt,a4paper]{article}
\usepackage[T1]{fontenc}
\usepackage[margin=25mm]{geometry}
\usepackage{amsmath,amssymb,amsthm}
\usepackage{xcolor}
\usepackage{enumitem}
\usepackage{tikz}
\usetikzlibrary{arrows.meta,calc}
\usepackage[hidelinks,pdftitle={Arc-disjoint Hamilton cycles and k-linkedness in digraphs of bounded independence number}]{hyperref}

\setlist{itemsep=1pt,parsep=0pt,topsep=3pt}
\newcommand{\calP}{\mathcal P}

\newcommand{\ind}[1]{\langle #1\rangle}

\newtheorem{theorem}{Theorem}[section]
\newtheorem{lemma}[theorem]{Lemma}
\newtheorem{problem}[theorem]{Problem}

\newtheorem{conjecture}[theorem]{Conjecture}
\newtheorem{claim}[theorem]{Claim}
\theoremstyle{plain}

\title{Arc-disjoint Hamilton cycles and {$k$}-linkedness in digraphs of bounded independence number}
\author{Jia Zhou \quad  Yunshu Gao\thanks{Corresponding author. Email: \texttt{gysh2004@gmail.com}.}\\[0.15em]
{\small School of Mathematics and Statistics, Ningxia University, Yinchuan, 750021, China}}
\date{}

\begin{document}
\setlength{\abovedisplayskip}{6pt plus 2pt minus 2pt}
\setlength{\belowdisplayskip}{6pt plus 2pt minus 2pt}
\setlength{\abovedisplayshortskip}{2pt plus 2pt}
\setlength{\belowdisplayshortskip}{4pt plus 2pt minus 2pt}
\maketitle

\begin{abstract}
A directed analogue of the Chv\'atal--Erd\H{o}s theorem is a well-known conjecture formulated by Jackson and Ordaz in [Discrete Mathematics 84 (1990), 241--254] (see also [European Journal of Combinatorics 33 (2012), 750--766]), asking whether every digraph with bounded independence number and sufficiently large connectivity admits a Hamilton cycle. In this paper, we resolve this problem by proving that, for all positive integers $a,t$, every $F(a,t)$-strong digraph with independence number at most $a$ contains $t$ pairwise arc-disjoint Hamilton cycles, where $F(a,t)=O(a^{10}\log^3(a+1)t^2)$. For fixed $a$, the quadratic dependence on $t$ is best possible even for tournaments. Setting $t=1$, our result establishes weaker versions of two problems posed by Bessy [Discrete Mathematics 308 (2008), 4108--4115] under a stronger connectivity condition. We further show that, for all positive integers $a,k$, every $K(a,k)$-strong digraph with independence number at most $a$ is $k$-linked, where $K(a,k)=O(a^5\log^2(a+1)k)$. This resolves two conjectures in [arXiv:2610.36895 (2026)]. To prove these results, we extend the notions of almost dominating sets and linkage structures to digraphs with bounded independence number.
\end{abstract}

\noindent {\textbf{Keywords.} Digraph, independence number, strong connectivity, linkage, Hamilton cycle.

}

\section{Introduction}
Chv\'atal--Erd\H{o}s-type conditions are classical sufficient conditions for the existence of subgraphs in terms of connectivity and independence number. A graph $G$ is \textbf{$k$-connected} if $|V(G)|>k$ and $G-S$ is connected for every $S\subseteq V(G)$ with $|S|<k$. We denote by $\boldsymbol{\kappa(G)}$ the connectivity of $G$ and by $\boldsymbol{\alpha(G)}$ the maximum size of a set of pairwise nonadjacent vertices in $G$. The classical result of Chv\'atal and Erd\H{o}s \cite{CE1972} states that every graph $G$ of order at least three with $\kappa(G)\ge\alpha(G)$ contains a Hamilton cycle. Several generalizations of the Chv\'atal--Erd\H{o}s theorem have been obtained; see \cite{JO1990,LBZ2018,OWW2011}.

In contrast, the situation is substantially different for digraphs. {A digraph $D$ is \textbf{$k$-strong} if $|V(D)|>k$ and $D-S$ is strong for every $S\subseteq V(D)$ with $|S|<k$. Let $\kappa(D)$ denote the largest such $k$ if $D$ is strong. Let} $\alpha_0(D)$ denote the maximum size of a set $S\subseteq V(D)$ such that $D[S]$ contains no arc, and let $\alpha_2(D)$ denote the maximum size of a set $S\subseteq V(D)$ such that $D[S]$ contains no cycle of length two. Then $\alpha_0(D)\le\alpha_2(D)$. Jackson \cite{Jackson1987} proved that every digraph $D$ with $\kappa(D)\ge 2^{\alpha_2(D)}(\alpha_2(D)+2)!$ contains a Hamilton cycle. This connectivity bound was improved by Ai and Shi \cite{AiShi2026}, who showed that $\kappa(D)\ge 12000a^2$ suffices when $\alpha_2(D)\le a$. Li and Ning \cite{LiNing2026} further improved the bound to $O(a(\log a)^4/(\log\log a)^2)$. Li and Ning also disproved the corresponding pancyclicity conjecture \cite[Theorem~1.4]{LiNing2026}, even for Hamiltonian digraphs. This does not disprove its Hamiltonian version. Most recently, Ai, Hao and Shi \cite{AiHaoShi2026} proved that there exists an absolute constant $C>0$ such that every digraph $D$ with $\kappa(D)\ge C\alpha_2(D)$ contains a Hamilton cycle.

Define $\alpha(D):=\alpha_0(D)$. Thus $\alpha(D)$ is precisely the independence number of the underlying graph of $D$. Nevertheless, the following basic question, discussed in \cite[Conjecture~3.4.4]{JO1990}, has remained open.

\begin{problem}\label{conj1}\cite{JO1990,KO2012}
Is there a function $f:\mathbb{N}\to\mathbb{N}$ such that, for every positive integer $a$, every digraph $D$ with $\kappa(D)\ge f(a)$ and $\alpha(D)\le a$ contains a Hamilton cycle?
\end{problem}

In this paper, we give an affirmative answer to Problem~\ref{conj1}. More generally, we establish a connectivity bound in terms of $a$ and $t$ that guarantees $t$ pairwise arc-disjoint Hamilton cycles in digraphs with independence number at most $a$.

\begin{theorem}\label{thm:hamilton-packing}
For all positive integers $a,t$, there exists a positive integer $F(a,t)$ such that every $F(a,t)$-strong digraph $D$ with $\alpha(D)\le a$ contains $t$ pairwise arc-disjoint Hamilton cycles. {Moreover, $F(a,t)\le\lceil10^{16}a^{10}\log^3(a+1)t^2\rceil$.}
\end{theorem}

Setting $t=1$ in Theorem~\ref{thm:hamilton-packing} gives an affirmative answer to Problem~\ref{conj1}. {A \textbf{cycle factor} is a family of pairwise vertex-disjoint cycles covering all vertices.} It also establishes weaker versions of the following two problems posed by Bessy~\cite{Bessy2008} under a stronger connectivity condition.

\begin{problem}\label{bessyconj1}
{\rm (Bessy~\cite[Problem~13.7.12]{BJG})}
Does there exist a function $f:\mathbb{N}\to\mathbb{N}$ such that every digraph $D$ with $\kappa(D)\ge\alpha(D)$ has a cycle factor consisting of at most $f(\alpha(D))$ cycles?
\end{problem}

\begin{conjecture}\label{bessyconj2}
{\rm (Bessy~\cite[Conjecture~13.5.4]{BJG})}
Let $D$ be a digraph with $\kappa(D)\ge\alpha(D)$ and let $a=\alpha(D)$. For every set of $a$ distinct vertices $x_1,\ldots,x_a$ of $D$, there exists an $a$-path factor $P_1,\ldots,P_a$ of $D$ such that $x_i$ is the initial vertex of $P_i$ for every $i\in[a]$.
\end{conjecture}

A Hamilton cycle is a cycle factor with one cycle, and deleting the arc entering each $x_i$ from a Hamilton cycle yields the required $a$-path factor. Thus Theorem~\ref{thm:hamilton-packing} guarantees both conclusions whenever $\kappa(D)\ge F(\alpha(D),1)$.

A digraph $D$ is \textbf{semicomplete} if every two distinct vertices are adjacent, and is a \textbf{tournament} if there is exactly one arc between every two distinct vertices. Thus a digraph $D$ is semicomplete if and only if $\alpha(D)=1$. By Camion's theorem~\cite{Camion1959} (see also~\cite[Corollary~1.5.2]{BJG}), every strong tournament of order at least three has a Hamilton cycle. Thomassen~\cite{Thomassen1982} posed the following problem (see also~\cite[Section~1]{KLOP2014}).

\begin{problem}\label{conj2}
For every positive integer $t$, does there exist an integer $f(t)$ such that every $f(t)$-strong tournament contains $t$ pairwise arc-disjoint Hamilton cycles?
\end{problem}

K\"uhn, Lapinskas, Osthus and Patel \cite{KLOP2014} answered Problem~\ref{conj2} affirmatively by establishing a connectivity bound of order $t^2\log^2 t$ and conjectured that $O(t^2)$ suffices. This conjecture was verified by Pokrovskiy \cite{Pok2017}. The quadratic dependence on $t$ is best possible by a construction of K\"uhn, Lapinskas, Osthus and Patel \cite{KLOP2014}. A natural extension of Problem~\ref{conj2} is to ask whether every digraph with bounded independence number and sufficiently large strong connectivity contains a prescribed number of arc-disjoint Hamilton cycles. Our main result, Theorem~\ref{thm:hamilton-packing}, gives an affirmative answer to this question.

A key tool for finding arc-disjoint Hamilton cycles is $k$-linkage; see \cite{KLOP2014,Pok2017}. A digraph $D$ is \textbf{$k$-linked} if $|V(D)|\ge 2k$ and, for every choice of $2k$ distinct vertices $s_1,\ldots,s_k,t_1,\ldots,t_k$ of $D$, there exist pairwise vertex-disjoint $(s_i,t_i)$-paths for every $i\in[k]$. Several results on $k$-linkage are known for tournaments and their generalizations; see, for instance, \cite{Thomassen1984,KLOP2014,Pok2015,MRWY2021,CHYZ2025,ZBY2026,JBJ2021,ZYJCTB,ZYarxiv}. Thomassen constructed digraphs of arbitrarily large strong connectivity which are not $2$-linked \cite{Thomassen1991}. Theorem~\ref{thm:linked} implies that the independence numbers of these counterexamples are unbounded. Recently, Bang-Jensen, Chen, Cheng and Yan~\cite[Conjectures~8.1 and~8.2]{BCCY2026} proposed the following conjectures.

\begin{conjecture}\label{conj3}
For every positive integer $a$, there exists an integer $K_a$ such that every $K_a$-strong digraph $D$ with $\alpha(D)\le a$ is $2$-linked.
\end{conjecture}

\begin{conjecture}\label{conj4}
For every positive integer $a$, there exists an integer $K_a^u$ such that every $K_a^u$-strong digraph $D$ with $\alpha(D)\le a$ is unilaterally $2$-linked.
\end{conjecture}

We establish the following sufficient connectivity condition for $k$-linkage, which in particular verifies Conjectures~\ref{conj3} and~\ref{conj4}.

\begin{theorem}\label{thm:linked}
For all positive integers $a,k$, there exists a positive integer $K(a,k)\le\lceil2\cdot10^8a^5\log^2(a+1)k\rceil$ such that every $K(a,k)$-strong digraph $D$ with $\alpha(D)\le a$ is $k$-linked.
\end{theorem}

In the proofs of Theorems~\ref{thm:hamilton-packing} and~\ref{thm:linked}, we use almost dominating sets (Lemma~\ref{hc:lem:near}) and short connecting paths (Lemma~\ref{hc:lem:short}). The Gallai--Milgram theorem (Theorem~\ref{hc:thm:GM}) and Menger's theorem (Theorem~\ref{hc:thm:Menger}) provide path covers and disjoint paths, respectively. Tur\'an's theorem (Theorem~\ref{hc:thm:turan}) is used in the construction of the almost dominating sets. To obtain the prescribed linkage, we first choose short paths between two sets of vertices. Menger's theorem then gives disjoint paths in the opposite direction with an unspecified pairing. A lower bound on the sizes of the out-neighbourhoods in an auxiliary digraph allows us to recover the prescribed pairing. For the packing, we construct the long paths for all $t$ Hamilton cycles by a single application of Theorem~\ref{thm:linked}. Two possible choices of short paths allow us to join two paths or close a path into a cycle while retaining all long paths.

The rest of the paper is organized as follows. Section~\ref{sec:prelim} gives the notation and the common tools. Sections~\ref{sec:linked} and~\ref{sec:packing} prove Theorems~\ref{thm:linked} and~\ref{thm:hamilton-packing}, respectively.

\section{Preliminaries}\label{sec:prelim}
Unless otherwise specified, our terminology and notation follow~\cite{BJG}. For each nonnegative integer $r$, let $\boldsymbol{[r]}=\{1,\ldots,r\}$.

\subsection{Notation and terminology}
A \textbf{directed pseudograph} may have \textbf{loops} and \textbf{parallel arcs}. A directed pseudograph without loops is a \textbf{directed multigraph}. A \textbf{digraph} $\boldsymbol{D}=(V,A)$ has a finite nonempty \textbf{vertex set} $\boldsymbol{V(D)}=V$ and an \textbf{arc set} $\boldsymbol{A(D)}$. {A digraph has no loops or parallel arcs.} Define the \textbf{order} and \textbf{size} of $D$ by $\boldsymbol{|D|}=|V|$ and $\boldsymbol{|A(D)|}$, respectively. The \textbf{arc} $(u,v)$ is denoted by $\boldsymbol{uv}$. If $uv\in A$, then $u$ \textbf{dominates} $v$, denoted by $\boldsymbol{u\to v}$. For $v\in V$, the \textbf{out-neighbourhood} and \textbf{in-neighbourhood} are
$\boldsymbol{N_D^+(v)}=\{w\in V\setminus\{v\}:vw\in A\}$ and
$\boldsymbol{N_D^-(v)}=\{w\in V\setminus\{v\}:wv\in A\}$, respectively.
Their elements are the \textbf{out-neighbours} and \textbf{in-neighbours} of $v$. {For $X\subseteq V$, set $N_D^\pm(X)=(\bigcup_{x\in X}N_D^\pm(x))\setminus X$. Write $d_D^\pm(v)=|N_D^\pm(v)|$.}
The \textbf{neighbourhood} $\boldsymbol{N_D(v)}=N_D^+(v)\cup N_D^-(v)$ consists of the \textbf{neighbours} of $v$. For $X,Y\subseteq V$, write $\boldsymbol{(X,Y)_D}=\{uv\in A:u\in X,\ v\in Y\}$.
Define $\boldsymbol{d_D^+(X)}=|(X,V\setminus X)_D|$ and
$\boldsymbol{d_D^-(X)}=|(V\setminus X,X)_D|$.
 The \textbf{minimum out-degree} and \textbf{minimum in-degree} are
$\boldsymbol{\delta^+(D)}=\min_{v\in V} d_D^+(v)$ and
$\boldsymbol{\delta^-(D)}=\min_{v\in V} d_D^-(v)$.
The \textbf{minimum semi-degree} is $\boldsymbol{\delta^0(D)}=\min\{\delta^+(D),\delta^-(D)\}$.

The \textbf{underlying graph} $\boldsymbol{UG(D)}$ is the graph on $V$ in which two vertices are adjacent exactly when they are adjacent in $D$. The \textbf{induced subdigraph} $\boldsymbol{D\ind{X}}$ has vertex set $X$ and arc set $(X,X)_D$.
For $X\subsetneq V$ and $F\subseteq A$, let $\boldsymbol{D-X}=D\ind{V\setminus X}$ and $\boldsymbol{D-F}=(V,A\setminus F)$.
The \textbf{converse} of $D$ is obtained by reversing every arc.
A \textbf{walk} $\boldsymbol{W}=v_1a_1v_2\cdots a_{r-1}v_r$ has $r\ge1$ and $a_i=v_iv_{i+1}\in A$ for each $i\in[r-1]$. We write $v_1\cdots v_r$ when the arcs are clear.
Its \textbf{initial vertex} is $v_1$, its \textbf{terminal vertex} is $v_r$ and its \textbf{length} is $r-1$.  If $v_1=x$ and $v_r=y$, then $W$ is an \textbf{$\boldsymbol{(x,y)}$-walk}.
A walk with distinct vertices is a \textbf{path}. A walk with $r\ge3$, $v_r=v_1$ and $v_1,\ldots,v_{r-1}$ distinct is a \textbf{cycle}. {For a path $P$ and vertices $x,y$ in this order on $P$, let $P[x,y]$ denote its $(x,y)$-subpath; for a cycle, use the same notation for the directed subpath from $x$ to $y$, when $x\ne y$.}
For $X,Y\subseteq V$, an \textbf{$\boldsymbol{(X,Y)}$-path} is an $(x,y)$-path $P$ with $x\in X$, $y\in Y$ and $V(P)\cap(X\cup Y)=\{x,y\}$.

Paths are \textbf{disjoint}, or \textbf{vertex-disjoint}, if their vertex sets are pairwise disjoint. {A \textbf{path-factor} of $D$ is a family of disjoint paths covering $V(D)$. For a family $\mathcal P$ of paths, set $V(\mathcal P)=\bigcup_{P\in\mathcal P}V(P)$ and $A(\mathcal P)=\bigcup_{P\in\mathcal P}A(P)$, and let $i(\mathcal P)$ and $t(\mathcal P)$ be its sets of initial and terminal vertices, respectively.} They are \textbf{internally disjoint} if no internal vertex of one lies on any other.  A connected acyclic graph is a \textbf{tree}. For walks, $\boldsymbol{P\circ Q}$ denotes concatenation at a common end, with $P$ traversed first. For $v\in V\setminus\{x,y\}$, we call an arc $xy$ an \textbf{insert arc} for $v$ if $xv,vy\in A$. If a cycle contains $xy$ and avoids $v$, replacing $xy$ by $xvy$ inserts $v$ between $x$ and $y$.

\subsection{Basic results}
We use the following set version of Menger's theorem.
\begin{theorem}\label{hc:thm:Menger}\cite[Theorem~5.4.1(b)]{BJG}
Let $D$ be $k$-strong and let $X,Y\subseteq V(D)$ be disjoint $k$-sets. Then $D$ contains $k$ pairwise vertex-disjoint $(X,Y)$-paths.
\end{theorem}

The Gallai--Milgram theorem~\cite{GM} bounds the number of paths in a minimum path-factor.
\begin{theorem}\label{hc:thm:GM} \cite[Theorem~13.5.2]{BJG}
The vertex set of every digraph $D$ can be covered by at most $\alpha(D)$ pairwise vertex-disjoint paths.
\end{theorem}

We use the result of Bondy and Murty to control the terminal vertices of the paths.
\begin{lemma}\label{lem:bondy}~\cite[Lemma~12.4]{BM}
Let $\calP$ be a path-factor of $D$ with $|\calP|>\alpha(D)$.
There is a path-factor $\mathcal Q$ of $D$ with $|\mathcal Q|=|\calP|-1$ such that every initial vertex of $\mathcal Q$ is an initial vertex of $\calP$ and every terminal vertex of $\mathcal Q$ is a terminal vertex of $\calP$.
\end{lemma}

The next bound is the induced subgraph form of~\cite[Proposition~5.2.2]{Diestel}.
\begin{lemma}\label{lem:colour}~\cite{Diestel}
Let $d$ be a nonnegative integer. If every nonempty induced subgraph of a graph $G$ has average degree at most $d$, then $\chi(G)\le d+1$.
\end{lemma}
\begin{lemma}\label{hc:lem:loss}
Let $D'$ be a spanning subdigraph of $D$, let $\varnothing\ne W\subseteq V(D)$ and let $\ell\ge0$ be an integer.
If $d_{D'}^\pm(v)\ge d_D^\pm(v)-\ell$ for every $v\in W$, then $\alpha(D'\ind{W})\le(2\ell+1)\alpha(D)$.
\end{lemma}
\begin{proof}
Let $I$ be a maximum independent set of $D'\ind{W}$.
Each edge of $G=UG(D\ind{I})$ corresponds to at least one arc deleted from $D$.
For every $v\in I$,
$d_G(v)\le d_D^+(v)-d_{D'}^+(v)+d_D^-(v)-d_{D'}^-(v)\le2\ell$.
By Lemma~\ref{lem:colour}, $\chi(G)\le2\ell+1$. Each colour class is independent in $D$, so $|I|\le(2\ell+1)\alpha(D)$.
\end{proof}

Applying Tur\'an's theorem~\cite[Theorem~7.1.1]{Diestel} to the complement gives the following.
\begin{theorem}\label{hc:thm:turan}
Let $a$ be a positive integer. Every graph $G$ of order $n$ with $\alpha(G)\le a$ has at least $n(n-a)/(2a)$ edges.
\end{theorem}

\subsection{Almost dominating sets and connecting paths}

Lemma \ref {hc:lem:near} guarantees the existence of an almost dominating set in digraphs with bounded independence number.
\begin{lemma}\label{hc:lem:near}\label{lem:weighted}
Let $a$ be a positive integer and let
${c=\max\{12,1+\lceil \frac{\ln(24a(4a+4))}
{\ln\left(\frac{2a}{2a-1}\right)} \rceil\}}$.
Suppose $D$ is a digraph on at least $ac$ vertices with $\alpha(D)\le a$.
Then there are a set $B\subseteq V(D)$ with
$|B|= ac$, pairwise disjoint sets
$E_1,\ldots,E_a\subseteq V(D)\setminus B$,
and nonnegative integers $\lambda_1,\ldots,\lambda_a$
such that
\begin{enumerate}[label=\textup{(\roman*)}]
\item $N_D^+(v)\cap B\ne\varnothing$ for every
$v\in V(D)\setminus(B\cup\bigcup_{i\in[a]}E_i)$;

\item $d_D^+(v)\ge\lambda_i$ for every
$i\in[a]$ and every $v\in E_i$;

\item For every real $d\ge0$, let
$E(d)=\bigcup_{\lambda_i\le d}E_i$. Then $|E(d)|\le d/100.$
\end{enumerate}
The assertions hold with all arcs reversed.
\end{lemma}
\begin{proof}
 For every digraph $H$ of order $n$ with $\alpha(H)\le a$, Theorem~\ref{hc:thm:turan} applied to $UG(H)$ gives $|A(H)|\ge n(n-a)/(2a)$. Thus there is a vertex $u\in V(H) $ with $1+d_H^-(u)\ge \frac n{2a}$. Namely,
\begin{equation}\label{eq:greedy}
\text{every digraph $H$ of order $n$ with $\alpha(H)\le a$ contains a vertex $u$ with } 1+d_H^-(u)\ge \frac n{2a}.
\end{equation}

We prove by induction on $a$ that, for every nonempty
digraph $D$ with $\alpha(D)\le a$ and every integer
$\ell\ge2$, there exist a set $B\subseteq V(D)$,
pairwise disjoint sets $E_1,\ldots,E_a\subseteq V(D)\setminus B$,
and nonnegative integers $\lambda_1,\ldots,\lambda_a$
satisfying {\rm (i)}, {\rm (ii)}, and $|B|\le a\ell,\qquad |E_i|\le \left(1-\frac1{2a}\right)^{\ell-1}\lambda_i \quad\text{for every }i\in[a].$
Choose a vertex $v$ of minimum out-degree in $D$. Set $B''=\{v\}$, $U_0=N_D^+(v)\setminus N_D^-(v)$ and $\lambda_a=|U_0|$.
Every vertex of $N_D^-(v)$ already has an out-neighbour in $B''$.

 For each $r\in[\ell-1]$, take $U_r=\varnothing$ if $U_{r-1}=\varnothing$.
Otherwise apply \eqref{eq:greedy} with $H:=D\ind{U_{r-1}}$ to obtain a vertex $u_r\in U_{r-1}$ with $1+{d_{D\ind{U_{r-1}}}^-(u_r)}\ge \frac {|U_{r-1}|}{2a}$, then put $u_r$ into $B''$ and set $U_r=U_{r-1}\setminus(\{u_r\}\cup N_D^-(u_r))$. Thus $|U_r|\le(1-1/(2a))|U_{r-1}|$. Repeat this operation $\ell -1$ times. {Set $E_a=U_{\ell-1}$. We obtain}
\begin{equation}\label{B''}
 |B''|\le\ell,\quad |E_a|\le(1-1/(2a))^{\ell-1}\lambda_a,\quad \text{and} \quad
 U_0\setminus(B''\cup E_a)\subseteq N_D^-(B'').
\end{equation}
Also, every $w\in E_a$ satisfies $d_D^+(w)\ge d_D^+(v)\ge\lambda_a$ by the choice of $v$.

Let $W=V(D)\setminus(\{v\}\cup N_D(v))$. If $W=\varnothing$, take $B'=\varnothing$ and set $E_i=\varnothing$ and $\lambda_i=0$ for every $i\in[a-1]$. Otherwise $\alpha(D\ind{W})\le a-1$. In particular, $W=\varnothing$ when $a=1$. For $W\ne\varnothing$, induction gives a set $B'\subseteq W$ and $a-1$ pairs $\{(E_i,\lambda_i):i\in[a-1]\}$ satisfying $|B'|\le(a-1)\ell \text{ \ and \ } |E_i|\le \left(1-\frac1{2a}\right)^{\ell-1}\lambda_i \quad\text{for every }i\in[a-1].$
Set $B^*:=B'\cup B''$. Then $|B^*|\le a\ell$, and $B^*$ together with $(E_i,\lambda_i)$, $i\in[a]$, satisfies \textup{(i)} and \textup{(ii)}, and $|E_i|\le(1-1/(2a))^{\ell-1}\lambda_i$ for every $i\in[a]$. This completes the induction.

Take $\ell=c$. Since $|V(D)|\ge ac$, choose a set $B_0\subseteq V(D)\setminus B^*$ with $|B_0|=ac-|B^*|$. Set $B:=B^*\cup B_0$ and update $E_i:=E_i\setminus B_0$ for every $i\in[a]$. Thus $|B|=ac$.

Finally, we show (iii). By the definition of $c$, we have $a\left(1-\frac1{2a}\right)^{c-1}
\le \frac{1}{24(4a+4)}.$ Consequently,
\[
\begin{aligned}
|E(d)|
&\le \sum_{\lambda_j\le d}|E_j|\le \left(1-\frac1{2a}\right)^{c-1}
\sum_{\lambda_j\le d}\lambda_j\le a\left(1-\frac1{2a}\right)^{c-1}d\le \frac{d}{24(4a+4)}
\le \frac d{100}.
\end{aligned}
\]
This completes the proof.
\end{proof}

An \textbf{almost in-dominating set} $\boldsymbol{B}$ with exceptional pairs $(E_i,\lambda_i)$, $i\in[a]$, is a set satisfying Lemma~\ref{hc:lem:near}(i)--(iii). The definition of an \textbf{almost out-dominating set} is obtained by reversing all arcs.

\begin{lemma}\label{hc:lem:short}\label{lem:joint}
Let $a,p\ge1$ and $1\le\ell\le10$ be integers. Suppose $D$ is a digraph with $\alpha(D)\le a$. Let $U_1,\ldots,U_p\subseteq V(D)$ and let $I_1,\ldots,I_p$ be pairwise disjoint subsets of $V(D)$ such that $I_j$ is an almost in-dominating set in $D-U_j$ for every $j\in[p]$. Suppose $\bigcup_{j\in[p]}(I_j\cup U_j)\subseteq Z\subseteq V(D)$ and $v\in V(D)\setminus Z$.
\begin{enumerate}[label=\textup{(\roman*)},itemsep=0pt,topsep=2pt,partopsep=0pt]
\item If $\delta^+(D)>2(|Z|+a+1)$, then there exist $y\in I_1$ and a $(v,y)$-path $P$ of length at most $a+1$ with $V(P)\cap Z=\{y\}$.

\item If $\delta^+(D)>2(|Z|+\ell a+1)$, then there exist $w\in V(D)\setminus Z$ and a $(v,w)$-path $P$ in $D-Z$ of length at most $\ell a$ such that
\begin{equation}\label{eq:joint}
|\{j\in[p]:N_D^+(w)\cap I_j\ne\emptyset\}|
>(1-2/\ell)p.
\end{equation}
\end{enumerate}
The dual assertions hold.
\end{lemma}

\begin{proof}
We first prove \textup{(i)}. Let $(E_h,\lambda_h)$, $h\in[a]$, be the exceptional pairs associated with $I_1$ in $D-U_1$. For each $d\ge0$, let $E(d):=\bigcup_{\lambda_h\le d}E_h$. For each $u\in V(D)\setminus Z$, let
$r(u):=|\{h\in[a]:\lambda_h\le d_D^+(u)\}|$.
By Lemma~\ref{hc:lem:near}(iii), $|E(d)|\le d/100$.

Set $v_0:=v$. {If $N_D^+(v_0)\cap I_1=\emptyset$, then $r(v_0)\ge1$ by Lemma~\ref{hc:lem:near}(i)--(ii).} Suppose we have constructed a path $v_0\cdots v_j$ in $D-Z$ with $j<a$ and $N_D^+(v_j)\cap I_1=\emptyset$. Since $\delta^+(D)>2(|Z|+a+1)$ and $|E(d_D^+(v_j))|\le d_D^+(v_j)/100$, choose $v_{j+1}\in N_D^+(v_j)\setminus \bigl(Z\cup E(d_D^+(v_j))\cup\{v_0,\ldots,v_j\}\bigr).$
If $N_D^+(v_{j+1})\cap I_1=\emptyset$, then by Lemma~\ref{hc:lem:near}(i)--(ii), there exists $h\in[a]$ such that $v_{j+1}\in E_h$ and $\lambda_h\le d_D^+(v_{j+1})$. Since $v_{j+1}\notin E(d_D^+(v_j))$, we have $d_D^+(v_j)<\lambda_h\le d_D^+(v_{j+1}).$
Hence $r(v_{j+1})\ge r(v_j)+1$. If $N_D^+(v_j)\cap I_1=\emptyset$ for every $j=0,\ldots,a$, then $r(v_a)\ge r(v_0)+a\ge a+1$, a contradiction to $r(v_a)\le a$. Thus there exists $j\in\{0,\ldots,a\}$ such that $N_D^+(v_j)\cap I_1\ne\emptyset$. Choose $y\in N_D^+(v_j)\cap I_1$. Then $P:=v_0\cdots v_jy$ is a $(v,y)$-path of length at most $a+1$ with $V(P)\cap Z=\{y\}$.

We now prove \textup{(ii)}. For each $j\in[p]$, let $(E_{j,i},\lambda_{j,i})_{i\in[a]}$
be the exceptional pairs associated with $I_j$. A vertex $u\in V(D)\setminus Z$ is \textbf{bad} if \eqref{eq:joint} fails for $u$.
For each bad vertex $u\in V(D)\setminus Z $, there exist at least $2p/\ell$ indices $j$ such that  $N_D^+(u)\cap I_j=\varnothing$.
For each such $j$, there exists an index $i\in[a]$
such that
$u\in E_{j,i}$ and
$\lambda_{j,i}\le d_{D-U_j}^+(u)\le d_D^+(u)$,
by Lemma~\ref{hc:lem:near}(i)--(ii) applied to $D-U_j$.

For every $u\in V(D)\setminus Z$, define ${r(u)}:=|\{(j,i): j\in[p], \ i\in [a], \ \lambda_{j,i}\le d_D^+(u)\}|$.
Given an integer $d\ge0$, let $F(d):=
\left\{
u\in V(D):
\left|\left\{(j,i): j\in[p], \ i\in [a], \
u\in E_{j,i},\ \lambda_{j,i}\le d
\right\}\right|
\ge \frac p\ell
\right\}.$
{By Lemma \ref{hc:lem:near} (iii) and $\ell\le10$,}
\begin{equation}\label{eq:badcount}
 \frac p\ell |F(d)|\le\sum_{j=1}^p\sum_{i:\lambda_{j,i}\le d}|E_{j,i}|\le\frac{pd}{100}.
\end{equation}
We proceed to construct the required paths.
Start with $v_0=v$ and stop at the first vertex satisfying \eqref{eq:joint}. Suppose now we have constructed the subpath $v_0v_1\cdots v_j$ and suppose that $v_j$ is bad with $j<\ell a$.
Choose
$v_{j+1}\in N_D^+(v_j)\setminus(Z\cup F(d_D^+(v_j))\cup\{v_0,\ldots,v_j\})$.
Such a choice is possible since $|Z|+j+1<d_D^+(v_j)/2$ by the lower bound of $\delta^+(D)$ and $|F(d_D^+(v_j))|\le d_D^+(v_j)/10$ by \eqref{eq:badcount}.

If $v_{j+1}$ is bad, then $\left|\left\{(s,i): s\in[p], \ i\in [a], \ v_{j+1}\in E_{s,i},\ \lambda_{s,i}\le d_D^+(v_{j+1}) \right\}\right|\ge\frac{2p}{\ell}.$
Set $d:=d_D^+(v_j)$. Since $v_{j+1}\notin F(d)$, fewer than $p/\ell$ of these pairs satisfy $\lambda_{s,i}\le d$. Consequently, $\left|\left\{(s,i): s\in[p], \ i\in [a], \ v_{j+1}\in E_{s,i},\ d<\lambda_{s,i}\le d_D^+(v_{j+1}) \right\}\right|>\frac p\ell.$
In particular, $d_D^+(v_{j+1})>d=d_D^+(v_j)$. Since every pair counted in $r(v_j)$ is also counted in $r(v_{j+1})$, we obtain
\[
\begin{aligned}
r(v_{j+1})
&\ge r(v_j)+
\left|\left\{(s,i)\in[p]\times[a]:
v_{j+1}\in E_{s,i},\
d<\lambda_{s,i}\le d_D^+(v_{j+1})
\right\}\right|>r(v_j)+\frac p\ell.
\end{aligned}
\]
If $v_0,\ldots,v_{\ell a}$ are all bad, then
$r(v_{\ell a})>r(v_0)+\ell a\cdot p/\ell\ge ap$,
contrary to $r(v_{\ell a})\le ap$. Thus there is a least $j\le\ell a$ for which $v_j$ satisfies \eqref{eq:joint}. Set $w:=v_j$ and $P:=v_0\cdots v_j$. The dual assertions follow by reversing all arcs.
\end{proof}

\subsection{Trees of short paths}
A \textbf{short path} has length at most $2a+3$. For a path $P$, let $\operatorname{Int}(P)$ denote its set of internal vertices.

\begin{lemma}\label{lem:local}
Let $a$ be a positive integer, let $D$ be a digraph and let $U,W,Z\subseteq V(D)$. Suppose $\alpha(D)\le a$, $\kappa(D)>|Z|$ and $\delta^0(D)>2(|Z|+a+1)$. Let $O$ and $I$ be disjoint nonempty almost out-dominating and almost in-dominating sets in $D-U$ and $D-W$, respectively, with $O\cup I\cup U\cup W\subseteq Z$. Let $H$ be the bipartite graph on $O\cup I$ with
\[
 E(H)=\{xy:x\in O,\ y\in I,\ \text{there is a short $(x,y)$-path $P$ with }V(P)\cap Z=\{x,y\}\}.
\]
Then $H$ is connected.
\end{lemma}
\begin{proof}
For each $v\in V(D)\setminus Z$, let $O(v)$ and $I(v)$ be the sets of $x\in O$ and $y\in I$ for which there are an $(x,v)$-path $P_{xv}$ and a $(v,y)$-path $P_{vy}$, respectively, of length at most $a+1$ with $V(P_{xv})\cap Z=\{x\}$ and $V(P_{vy})\cap Z=\{y\}$. By Lemma~\ref{hc:lem:short}(i) applied to $I$ with deleted set $W$ and its dual applied to $O$ with deleted set $U$, both sets are nonempty. For $x\in O(v)$ and $y\in I(v)$, the walk $P_{xv}\circ P_{vy}$ contains an $(x,y)$-path of length at most $2a+2$ whose interior avoids $Z$. Hence $xy\in E(H)$. Let $\mathcal C(v)$ be the component of $H$ containing $O(v)\cup I(v)$.

For every $uv\in A(D-Z)$, choose $x\in O(u)$ and $y\in I(v)$. The walk $P_{xu}\circ uv\circ P_{vy}$ contains an $(x,y)$-path of length at most $2a+3$ whose interior avoids $Z$. Thus $xy\in E(H)$ and $\mathcal C(u)=\mathcal C(v)$. Since $D-Z$ is strong, $\mathcal C(v)$ is the same component $\mathcal C$ for every $v\in V(D)\setminus Z$. Since $\delta^0(D)>|Z|$, for each $x\in O$ choose $u_x\in N_D^+(x)\setminus Z$, and for each $y\in I$ choose $v_y\in N_D^-(y)\setminus Z$. Then $x\in O(u_x)$ and $y\in I(v_y)$. Hence $O\cup I\subseteq V(\mathcal C)$, so $H$ is connected.
\end{proof}

\begin{lemma}\label{lem:treepairs}
Let $a$ be a positive integer and let $c$ be as in Lemma~\ref{lem:weighted}. Let $D$ be a digraph and let $U,Z_0\subseteq V(D)$. Suppose $\alpha(D)\le a$ and
\begin{equation}\label{eq:treebudget}
\kappa(D)\ge2(|Z_0|+2ac+8(a+1)ac+a+1)+1.
\end{equation}
Let $I$ be an almost in-dominating set of size $ac$ in $D-U$ with $I\cup U\subseteq Z_0$, and let $s\in Z_0\setminus I$.

Then there exist an undirected tree $T_I$ on $I$ rooted at $r$, $ac$ pairwise disjoint ordered pairs $(t_v,v)$ with $v\in I$ and $t_v\in V(D)\setminus Z_0$, and $2ac$ pairwise internally vertex-disjoint paths $\{P_v,Q_v:v\in I\}$ of length at most $2a+3$, such that
\begin{enumerate}[label=\textup{(\roman*)},itemsep=0pt,topsep=2pt,partopsep=0pt]
\item For each $v\in I$, $P_v$ is a $(t_v,v)$-path.

\item For each $v\in I\setminus\{r\}$, $Q_v$ is a $(t_v,\operatorname{par}(v))$-path, where $\operatorname{par}(v)$ is the parent of $v$ in $T_I$, and $Q_r$ is a $(t_r,s)$-path.

\item For each $v\in I$,
$V(P_v)\cap(Z_0\cup\{t_u:u\in I\})=\{t_v,v\}$ and
\[
V(Q_v)\cap(Z_0\cup\{t_u:u\in I\})
=
\begin{cases}
\{t_v,\operatorname{par}(v)\},&v\ne r,\\
\{t_r,s\},&v=r.
\end{cases}
\]
\end{enumerate}
The dual assertion holds.
\end{lemma}

\begin{proof}
 By the dual of Lemma~\ref{lem:weighted}, choose an almost
out-dominating set $O_0$ of order $ac$ in $D-Z_0$.  Since $d_D^-(s)\ge\kappa(D)>|Z_0|+|O_0|$,
choose $v\in N_D^-(s)\setminus(Z_0\cup O_0)$. By the dual of Lemma~\ref{hc:lem:short}(i),
there exist $x\in O_0$ and an $(x,v)$-path $P_{xv}$
of length at most $a+1$ whose interior is disjoint
from $Z_0\cup O_0$, by applying the dual to $O_0$ with deleted set $Z_0$. Set $Q:=P_{xv}\circ vs$, an $(x,s)$-path of length at most $a+2$. Set $Z^{(0)}=Z_0\cup O_0\cup V(Q)$.
Since $\delta^+(D)>|Z^{(0)}|$, choose
$w_0\in N_D^+(x)\setminus Z^{(0)}$. By Lemma~\ref{hc:lem:short}(i) applied to $I$ with deleted set $U$ and forbidden set $Z^{(0)}$, there exist $r\in I$ and a $(w_0,r)$-path $P_{w_0r}$ of length at most $a+1$ whose interior
avoids $Z^{(0)}$. Thus $P_r:=xw_0\circ P_{w_0r}$ is an $(x,r)$-path
of length at most $a+2$, with
$V(P_r)\cap V(Q)=\{x\}$.
Set $t_r:=x$ and $Q_r:=Q$.

Let $F_0$ be the edgeless graph on vertex set $I$.
We construct a sequence of forests
$F_0,F_1,\ldots,F_{ac-1}$.
Suppose that $F_{j-1}$ has been constructed,
where $j\in[ac-1]$.
Set $\widehat Z_{j-1} = Z_0\cup V(P_r)\cup V(Q_r) \cup\bigcup_{h=1}^{j-1} \bigl(V(R_h)\cup V(R'_h)\bigr).$
By the dual of Lemma~\ref{lem:weighted}, choose an almost
out-dominating set $O_j$ of size $ac$ in
$D-\widehat Z_{j-1}$.
Set $Z^{(j)}=\widehat Z_{j-1}\cup O_j$. Let $H_j$ be the bipartite graph with bipartition $(O_j,I)$
such that $xy\in E(H_j)$ if and only if $D$ contains
a short $(x,y)$-path $P$ with
$V(P)\cap Z^{(j)}=\{x,y\}$. Then Lemma~\ref{lem:local} applied with deleted sets $\widehat Z_{j-1}$ and $U$ implies that $H_j$ is connected.

\begin{claim}\label{lem:tree}
There exist a spanning tree $T_j$ of $H_j$
and a family of pairwise internally vertex-disjoint paths
$\{P^{(j)}_{xy}:xy\in E(T_j)\}$ such that
$V(P^{(j)}_{xy})\cap Z^{(j)}=\{x,y\}$ and $|A(P^{(j)}_{xy})|\le 2(a+1)+1$
for every $xy\in E(T_j)$.
\end{claim}

\begin{proof}
Start with the edgeless forest $G_0$ on $O_j\cup I$. For $q=0,\ldots,2ac-2$, suppose that $G_q$
is a forest on $O_j\cup I$ with $q$ edges and
a family of pairwise internally vertex-disjoint paths $\mathcal P_q=\{P^{(j)}_{xy}:xy\in E(G_q)\}$
such that $V(P^{(j)}_{xy})\cap Z^{(j)}=\{x,y\}$ and $|A(P^{(j)}_{xy})|\le 2a+3$ for each $xy\in E(G_q)$. Set
$Z_{j,q}=Z^{(j)}\cup \bigcup_{xy\in E(G_q)} \bigl(V(P^{(j)}_{xy})\setminus\{x,y\}\bigr).$ Then $|Z_{j,q}|\le |Z^{(j)}|+2(a+1)q$. Let $H_{j,q}$ be the bipartite graph with bipartition
$(O_j,I)$ in which $xy\in E(H_{j,q})$ if and only if
$D$ contains a short $(x,y)$-path $P$ with
$V(P)\cap Z_{j,q}=\{x,y\}$.  Since $\widehat Z_{j-1}\cup U\cup O_j\cup I
\subseteq Z_{j,q}$,  we have $\kappa(D)>|Z_{j,q}|$ and
$\delta^0(D)>2(|Z_{j,q}|+a+1)$.
Thus Lemma~\ref{lem:local} implies that $H_{j,q}$
is connected.  If $G_q$ is disconnected, choose an edge
$xy\in E(H_{j,q})$ joining two distinct components
of $G_q$, and let $P^{(j)}_{xy}$ be a corresponding
short $(x,y)$-path with
$V(P^{(j)}_{xy})\cap Z_{j,q}=\{x,y\}$. Set $G_{q+1}:=G_q+xy$ and $\mathcal P_{q+1}:=\mathcal P_q\cup\{P^{(j)}_{xy}\}$. After $2ac-1$ steps, $G_{2ac-1}$ is a spanning tree
$T_j$ of $H_j$.
\end{proof}

Since $F_{j-1}$ has at least two components,
choose $y,y'\in I$ in distinct components of $F_{j-1}$.
Consider the unique $(y,y')$-path $L_j$ in $T_j$.
On $L_j$, there are two consecutive vertices
$y_j,y'_j\in I$ in distinct components of $F_{j-1}$.
Let $w_j\in O_j$ be their common neighbour in $T_j$. Let
$R_j=P^{(j)}_{w_jy_j}$ and
$R'_j=P^{(j)}_{w_jy'_j}$.
Set
$F_j=F_{j-1}+y_jy'_j$,
where $y_jy'_j$ is an undirected edge.
Since $y_j,y'_j$ belong to distinct components
of $F_{j-1}$, $F_j$ is a forest.
Moreover, the interiors of $R_j,R'_j$ are disjoint
and avoid $Z^{(j)}$.
After $ac-1$ steps, $F_{ac-1}$ is a spanning tree
on $I$. Set $T_I=F_{ac-1}$ and root $T_I$ at $r$.
For each $y\in I\setminus\{r\}$, let $j=j(y)$
be the unique index such that
$y\operatorname{par}(y)=y_jy'_j$.
Set $t_y=w_j$, let $P_y$ be the one of $R_j,R'_j$
ending at $y$, and let $Q_y$ be the other.
Thus $Q_y$ ends at $\operatorname{par}(y)$.
Together with $P_r,Q_r$ and $t_r=x$, these give
the required $2ac$ paths.

By construction, $\operatorname{Int}(P_r)\cap\operatorname{Int}(Q_r)=\varnothing$
and
$(\operatorname{Int}(P_r)\cup\operatorname{Int}(Q_r))\cap Z_0
=\varnothing$.
For each $j\in[ac-1]$, Claim~\ref{lem:tree} gives $\operatorname{Int}(R_j)\cap\operatorname{Int}(R'_j)=\varnothing$
and
$(\operatorname{Int}(R_j)\cup\operatorname{Int}(R'_j))
\cap\widehat Z_{j-1}=\varnothing$.
Since $\widehat Z_{j-1}$ contains $V(P_r)\cup V(Q_r)\cup\bigcup_{h\in[j-1]}(V(R_h)\cup V(R'_h))$ and $w_j\notin\widehat Z_{j-1}$,
the vertices $t_y$, $y\in I$, are distinct and
belong to $V(D)\setminus Z_0$.
Consequently, the interiors of all $2ac$ paths
are pairwise disjoint and avoid
$Z_0\cup\{t_y:y\in I\}$.

We next bound the sizes of the forbidden sets
used in Lemma~\ref{lem:local}.
Before the $j$-th application of Claim~\ref{lem:tree},
at most $j$ vertices $t_r,w_1,\ldots,w_{j-1}$
and $2j$ paths have been chosen outside $Z_0$.
Each path has at most $2(a+1)$ internal vertices,
and $|O_j|=ac$. Hence
$|Z^{(j)}|\le |Z_0|+ac+j+4(a+1)j$. Before the last edge is added in Claim~\ref{lem:tree},
at most $2ac-2$ additional paths have been chosen.
Thus every forbidden set $W$ used in
Lemma~\ref{lem:local} satisfies $|W|\le |Z_0|+2ac-1+8(a+1)(ac-1) \le |Z_0|+2ac+8(a+1)ac.$
The initial construction of $P_r,Q_r$ satisfies
the same bound. By \eqref{eq:treebudget}, every such $W$
satisfies $\kappa(D)>|W|$ and
$\delta^0(D)>2(|W|+a+1)$.
Moreover, at least $ac$ vertices remain outside
each forbidden set. Hence Lemma~\ref{lem:local} can be applied. This completes the proof. The assertion with all arcs
reversed follows by applying the same argument
to the converse of $D$.
\end{proof}

\begin{lemma}\label{lem:cutmultigraph}
For every positive integer $p$, there exists a directed pseudograph $\Gamma$ on $[p]$ such that $d_\Gamma^+(i)=d_\Gamma^-(i)=9$ for every $i\in[p]$ and
\begin{equation}\label{eq:expander}
d_\Gamma^+(U)\ge\min\{|U|,p-|U|\}
\quad\text{for every }U\subseteq[p],
\end{equation}
where degrees and cut sizes are counted with multiplicity.
\end{lemma}

\begin{proof}
Choose nine independent uniformly random permutations $\tau_1,\ldots,\tau_9$ of $[p]$. Define a directed pseudograph $\Gamma$ on $[p]$ by adding an arc $i\tau_r(i)$ for each $(i,r)\in[p]\times[9]$. Thus $d_\Gamma^+(i)=d_\Gamma^-(i)=9$ for every $i\in[p]$. Fix $U\subseteq[p]$ with $1\le u:=|U|\le p/2$. If $d_\Gamma^+(U)<u$, then at least $8u$ of the $9u$ arcs with tails in $U$ have heads in $U$.

For each $r\in[9]$ and each $J\subseteq U$ with $|J|=j$, $\Pr(\tau_r(J)\subseteq U) ={\binom uj}/{\binom pj}\le(u/p)^j.$
Since $\tau_1,\ldots,\tau_9$ are independent, for each $F\subseteq U\times[9]$ with $|F|=8u$, $\Pr(\tau_r(i)\in U\text{ for every }(i,r)\in F) \le(u/p)^{8u}.$
By the union bound, the probability that there exists a set $U\subseteq[p]$ with $|U|=u$ and $d_\Gamma^+(U)<u$ is at most
\[
\begin{aligned}
\binom pu\binom{9u}{8u}(u/p)^{8u}
&\le\left(\frac{\mathrm e\,9^9}{8^8}
(u/p)^7\right)^u\le0.491^u.
\end{aligned}
\]
Since $\sum_{u=1}^{\infty}0.491^u<1$, there exist permutations $\tau_1,\ldots,\tau_9$ such that $d_\Gamma^+(U)\ge|U|$ for every $U\subseteq[p]$ with $|U|\le p/2$. Since $d_\Gamma^+(i)=d_\Gamma^-(i)$ for every $i\in[p]$, we have $d_\Gamma^+(U)=d_\Gamma^+([p]\setminus U)$ for every $U\subseteq[p]$. Hence \eqref{eq:expander} holds.
\end{proof}

\section{Proof of Theorem~\ref{thm:linked}}\label{sec:linked}
In this section, suppose $D$ is a $K(a,k)$-strong digraph with
$\alpha(D)\le a$. Fix two disjoint $k$-sets $X=\{x_1,\ldots,x_k\}$ and $Y=\{y_1,\ldots,y_k\}$
of $V(D)$. Our aim is to find $k$ pairwise
vertex-disjoint paths $P_1,\ldots,P_k$ such that
$P_i$ is an $(x_i,y_i)$-path for every $i\in[k]$.
Let $c$ be as in Lemma~\ref{lem:weighted}. We take
\begin{equation}\label{hc:eq:K}
K(a,k):=(32\cdot4416+4)(a+1)a^2c^2k.
\end{equation}
{By the definition of $c$ and $\ln(2a/(2a-1))\ge1/(2a)$, for $a\ge2$ we have $c\le\max\{12,2+2a\ln(96a(a+1))\}\le18a\ln(a+1)$. The same bound holds for $a=1$, since $c=12$. Hence $K(a,k)\le(32\cdot4416+4)\cdot2\cdot18^2a^5\log^2(a+1)k<2\cdot10^8a^5\log^2(a+1)k$.}

\subsection{Outline of the proof}
We first use Lemmas~\ref{lem:weighted}, \ref{lem:treepairs} and~\ref{lem:cutmultigraph} to construct $p$ disjoint sets $M_i$ of $2ac+1$ ordered pairs $e=(t_e,s_e)$ and a family $\mathcal R$ of internally disjoint $(t_e,s_f)$-paths $R_{ef}$. Let $\mathcal M=\bigcup_{i\in[p]}M_i$ and let $T$ and $S$ be the sets of first and second entries of the pairs in $\mathcal M$, respectively. By Lemma~\ref{lem:joint}, we construct disjoint $(x_i,u_i)$-paths $P_i^+$ and $(v_i,y_i)$-paths $P_i^-$, $i\in[k]$. Menger's theorem then gives disjoint $(s_e,t_{\sigma(e)})$-paths $Q_e$, $e\in\mathcal M$, for a permutation $\sigma$ of $\mathcal M$. Define the auxiliary digraph $G$ on $\mathcal M$ by $A(G)=\{ef:e\ne f,\ R_{\sigma(e),f}\in\mathcal R\}$. By Claim~\ref{lem:perm}, deleting at most $p/46$ vertices from $G$ leaves a path of order at most $q$ between the prescribed entry and exit sets. Since $p=46qk$, we successively obtain $k$ disjoint auxiliary paths $W_i$. Each arc $ef$ of $W_i$ corresponds to $Q_e\circ R_{\sigma(e),f}\circ Q_f$ (Figure~\ref{fig:step4-linkage}). The resulting $(u_i,v_i)$-paths $L_i$ yield the required linkage $P_i^+\circ L_i\circ P_i^-$, $i\in[k]$.

\subsection{Completion of the proof}
\begin{proof}[Proof of Theorem~\ref{thm:linked}]
Define $D_0:=D-(X\cup Y)$. Set
\begin{align}
q&=46(2ac+1)+1,\qquad \qquad \qquad p=46qk,
\label{eq:q}\\
L_0=2(2ac+1)p+2(a+&1)(6ac+10)p, \ \ L_1=2ac+8(a+1)ac+2k(4a+1)+4a+1.
\label{eq:link-budget}
\end{align}
Since $ac\ge12$, by \eqref{eq:q} and \eqref{eq:link-budget},
$q\le96ac$, $p\le4416ack$,
$L_0\le16(a+1)acp$ and
$L_1\le16(a+1)ack$.
Thus $2k+2(L_0+L_1)\le(32\cdot4416+3)(a+1)a^2c^2k<K(a,k)$
by \eqref{hc:eq:K}.
Hence
\begin{equation}\label{eq:host}
\begin{aligned}
\delta^0(D)&\ge\kappa(D)>2k+2(L_0+L_1), \ \kappa(D_0)&\ge\kappa(D)-2k>2(L_0+L_1).
\end{aligned}
\end{equation}

\textbf{Step 1. Construct the almost dominating sets, the short paths $\mathcal R$ and the auxiliary digraph $G_0$.} {The forbidden set $Z$ used below consists of at most $2(2ac+1)p$ prescribed ends and at most $2(a+1)$ internal vertices for each of at most $(6ac+10)p$ short paths (including unused paths), so $|Z|\le L_0$ throughout. By \eqref{eq:host} and \eqref{eq:link-budget},}
\begin{equation}\label{eq:short-budget}
{\delta^0(D_0)\ge\kappa(D_0)>2(L_0+L_1)\ge2(L_0+2ac+8(a+1)ac+a+1).}
\end{equation} For each $i\in[p]$, let $U_i^+:=\bigcup_{j\in[i-1]}O_j$ and apply the dual of Lemma~\ref{lem:weighted} to $D_0-U_i^+$ to obtain an almost out-dominating set $O_i$ of size $ac$. Next, for each $i\in[p]$, let $U_i^-:=\bigcup_{j\in[p]}O_j\cup\bigcup_{j\in[i-1]}I_j$ and apply Lemma~\ref{lem:weighted} to $D_0-U_i^-$ to obtain an almost in-dominating set $I_i$ of size $ac$. Thus $O_1,\ldots,O_p,I_1,\ldots,I_p$ are pairwise disjoint. Set $Z:=\bigcup_{i\in[p]}(O_i\cup I_i)$.

For each $i\in[p]$, choose an arc $t_is_i\in A(D_0-Z)$, set $z_i:=(t_i,s_i)$ and $R_{z_iz_i}:=t_is_i$, and update $Z:=Z\cup\{t_i,s_i\}$. For each $i\in[p]$, apply Lemma~\ref{lem:treepairs} to $I_i$ in $D_0$ with $U=U_i^-$, $Z_0=Z$ and $s=s_i$. By \eqref{eq:short-budget}, we obtain a tree $T_{I_i}$ on $I_i$ rooted at $r_i^-$, $ac$ pairwise disjoint ordered pairs $(s'_v,v)$ with $v\in I_i$ and $s'_v\in V(D_0)\setminus Z$, and $2ac$ pairwise internally vertex-disjoint paths
$\mathcal R_{I_i}:=\{P_v,Q_v:v\in I_i\}$,
each of length at most $2a+3$, such that
\begin{enumerate}[label=\textup{(\roman*)},itemsep=0pt,topsep=2pt,partopsep=0pt]
\item $P_v$ is an $(s'_v,v)$-path for every $v\in I_i$;
\item $Q_v$ is an $(s'_v,\operatorname{par}(v))$-path for every $v\in I_i\setminus\{r_i^-\}$, where $\operatorname{par}(v)$ is the parent of $v$ in $T_{I_i}$;
\item $Q_{r_i^-}$ is an $(s'_{r_i^-},s_i)$-path.
\end{enumerate}
By Lemma~\ref{lem:treepairs}(iii), the interiors of the paths in $\mathcal R_{I_i}$ avoid $Z\cup\{s'_v:v\in I_i\}$. For each $v\in I_i$, set $S'_v:=(s'_v,v)$ and $R_{S'_vS'_v}:=P_v$. Set
\begin{align}
R_{S'_vS'_{\operatorname{par}(v)}}&:=Q_v\quad \text{ for each vertex  }v\in I_i\setminus\{r_i^-\},\ \ R_{S'_{r_i^-}z_i}:=Q_{r_i^-}.
\label{eq:in-tree-paths}
\end{align}
Update $Z:=Z\cup\bigcup_{P\in\mathcal R_{I_i}}V(P)$.

Next, for each $i\in[p]$, apply the dual of Lemma~\ref{lem:treepairs} to $O_i$ in $D_0$ with $U=U_i^+$, $Z_0=Z$ and $t=t_i$. By \eqref{eq:short-budget}, we obtain a tree $T_{O_i}$ on $O_i$ rooted at $r_i^+$, $ac$ pairwise disjoint ordered pairs $(v,t'_v)$ with $v\in O_i$ and $t'_v\in V(D_0)\setminus Z$, and $2ac$ pairwise internally vertex-disjoint paths
$\mathcal R_{O_i}:=\{P'_v,Q'_v:v\in O_i\}$,
each of length at most $2a+3$, such that
\begin{enumerate}[label=\textup{(\roman*)},itemsep=0pt,topsep=2pt,partopsep=0pt]
\item $P'_v$ is a $(v,t'_v)$-path for every $v\in O_i$;
\item $Q'_v$ is a $(\operatorname{par}(v),t'_v)$-path for every $v\in O_i\setminus\{r_i^+\}$, where $\operatorname{par}(v)$ is the parent of $v$ in $T_{O_i}$;
\item $Q'_{r_i^+}$ is a $(t_i,t'_{r_i^+})$-path.
\end{enumerate}
By the dual of Lemma~\ref{lem:treepairs}(iii), the interiors of the paths in $\mathcal R_{O_i}$ avoid $Z\cup\{t'_v:v\in O_i\}$. For each $v\in O_i$, set $T'_v:=(v,t'_v)$ and $R_{T'_vT'_v}:=P'_v$. Set
\begin{align}
R_{T'_{\operatorname{par}(v)}T'_v}&:=Q'_v\quad \text{ for each vertex }v\in O_i\setminus\{r_i^+\}, \ \ R_{z_iT'_{r_i^+}}:=Q'_{r_i^+}.
\label{eq:out-tree-paths}
\end{align}
Update $Z:=Z\cup\bigcup_{P\in\mathcal R_{O_i}}V(P)$.

For each $i\in[p]$, let $M_i:=\{z_i\}\cup\{S'_v:v\in I_i\}\cup\{T'_v:v\in O_i\}.$
Thus $|M_i|=2ac+1$. For each $i\in[p]$ and each $v\in I_i$, choose $w_v\in N^-_{D_0}(v)\setminus Z$. By \eqref{eq:short-budget} and the dual of Lemma~\ref{hc:lem:short}(i), applied to $w_v$ with $p=1$, $I_1=O_i$ in the converse, $U_1=U_i^+$ and forbidden set $Z$, there exist $x_v\in O_i$ and an $(x_v,w_v)$-path $P_v^+$ of length at most $a+1$ with $\operatorname{Int}(P_v^+)\cap Z=\emptyset$. Let $R_v^-:=P_v^+\circ w_vv$. Thus $R_v^-$ is an $(x_v,v)$-path of length at most $a+2$ with $\operatorname{Int}(R_v^-)\cap Z=\emptyset$. Set
\begin{equation}\label{eq:cross-in-paths}
R_{T'_{x_v}S'_v}:=R_v^-
\quad\text{for }v\in I_i,
\end{equation}
and update $Z:=Z\cup\operatorname{Int}(R_v^-)$ after each such choice.

Next, for each $i\in[p]$ and each $v\in O_i$, choose $w_v\in N^+_{D_0}(v)\setminus Z$. By \eqref{eq:short-budget} and Lemma~\ref{hc:lem:short}(i), applied to $w_v$ with $p=1$, $I_1=I_i$, $U_1=U_i^-$ and forbidden set $Z$, there exist $y_v\in I_i$ and a $(w_v,y_v)$-path $P_v^-$ of length at most $a+1$ with $\operatorname{Int}(P_v^-)\cap Z=\emptyset$. Let $R_v^+:=vw_v\circ P_v^-$. Thus $R_v^+$ is a $(v,y_v)$-path of length at most $a+2$ with $\operatorname{Int}(R_v^+)\cap Z=\emptyset$. Set
\begin{equation}\label{eq:cross-out-paths}
R_{T'_vS'_{y_v}}:=R_v^+
\quad\text{if }x_{y_v}\ne v,
\end{equation}
and update $Z:=Z\cup\operatorname{Int}(R_v^+)$ after each such choice.

For each $i\in[p]$, define a digraph $G_i$ on $M_i$ with arc set
\begin{align}
A(&G_i):={}
\{S'_vS'_{\operatorname{par}(v)}:v\in I_i\setminus\{r_i^-\}\}
\cup\{S'_{r_i^-}z_i\}\notag\\
&\cup\{T'_{\operatorname{par}(v)}T'_v:v\in O_i\setminus\{r_i^+\}\}
\cup\{z_iT'_{r_i^+}\} \cup\{T'_{x_v}S'_v:v\in I_i\}
\cup\{T'_vS'_{y_v}:v\in O_i\},
\label{eq:local-arcs}
\end{align}
see Figure~\ref{fig:local-strong}. By \eqref{eq:in-tree-paths}--\eqref{eq:cross-out-paths}, for each $ef\in A(G_i)$, where $e=(t_e,s_e)$ and $f=(t_f,s_f)$, $R_{ef}$ is a $(t_e,s_f)$-path of length at most $2a+3$.

\begin{claim}\label{clm:local-strong}
$G_i$ is strong for every $i\in[p]$.
\end{claim}

\begin{proof}
Fix $i\in[p]$. By \eqref{eq:local-arcs}, the arcs
$S'_vS'_{\operatorname{par}(v)}$, $v\in I_i\setminus\{r_i^-\}$, and $S'_{r_i^-}z_i$ form an in-branching rooted at $z_i$. Similarly, the arcs
$T'_{\operatorname{par}(v)}T'_v$, $v\in O_i\setminus\{r_i^+\}$, and $z_iT'_{r_i^+}$ form an out-branching rooted at $z_i$. Thus $G_i$ contains an $(S'_v,z_i)$-path for every $v\in I_i$ and a $(z_i,T'_v)$-path for every $v\in O_i$. By \eqref{eq:local-arcs}, $G_i$ also contains a $(z_i,S'_v)$-path for every $v\in I_i$ and a $(T'_v,z_i)$-path for every $v\in O_i$. Hence $G_i$ contains an $(e,z_i)$-path and a $(z_i,e)$-path for every $e\in M_i\setminus\{z_i\}$, so $G_i$ is strong.
\end{proof}

\begin{figure}[htbp]
\centering
\begin{tikzpicture}[
    x=1cm,y=1cm,
    >=Stealth,
    font=\small,
    pt/.style={circle,fill=black,inner sep=1.3pt},
    arc/.style={->,line width=.55pt},
    inarc/.style={arc,blue!75!black},
    outarc/.style={arc,orange!85!black},
    backarc/.style={arc,red!85!black},
    extraarc/.style={arc,violet!85!black}
]

\foreach \j in {1,...,5}{
    \node[pt,label=above left:$S'_{y_\j}$]
        (S\j) at (0,{-(\j-1)}) {};
    \node[pt,label=above right:$T'_{x_\j}$]
        (T\j) at (7,{-(\j-1)}) {};
}
\node[pt,label=above:$z_i$] (z) at (3.5,0) {};

\draw[inarc] (S1)--node[above] {$Q_{y_1}$} (z);
\draw[inarc] (S2)--node[right] {$Q_{y_2}$} (S1);
\draw[inarc] (S3) to[bend left=30]
    node[left] {$Q_{y_3}$} (S1);
\draw[inarc] (S4)--node[right] {$Q_{y_4}$} (S3);
\draw[inarc] (S5) to[bend left=30]
    node[left] {$Q_{y_5}$} (S3);

\draw[outarc] (z)--node[above] {$Q'_{x_1}$} (T1);
\draw[outarc] (T1)--node[left] {$Q'_{x_2}$} (T2);
\draw[outarc] (T1) to[bend left=30]
    node[right] {$Q'_{x_3}$} (T3);
\draw[outarc] (T3)--node[left] {$Q'_{x_4}$} (T4);
\draw[outarc] (T3) to[bend left=30]
    node[right] {$Q'_{x_5}$} (T5);

\draw[backarc] (T1) to[bend left=8]
    node[pos=.35,below] {$R^-_{y_1}$} (S1);

\foreach \j in {2,...,5}{
    \draw[backarc] (T\j)--
        node[pos=.28,above] {$R^-_{y_\j}$} (S\j);
}

\draw[extraarc] (T5) to[out=165,in=-25]
    node[pos=.58,above left] {$R^+_{x_5}$} (S2);

\end{tikzpicture}
\caption{An illustration of $G_i$.}
\label{fig:local-strong}
\end{figure}
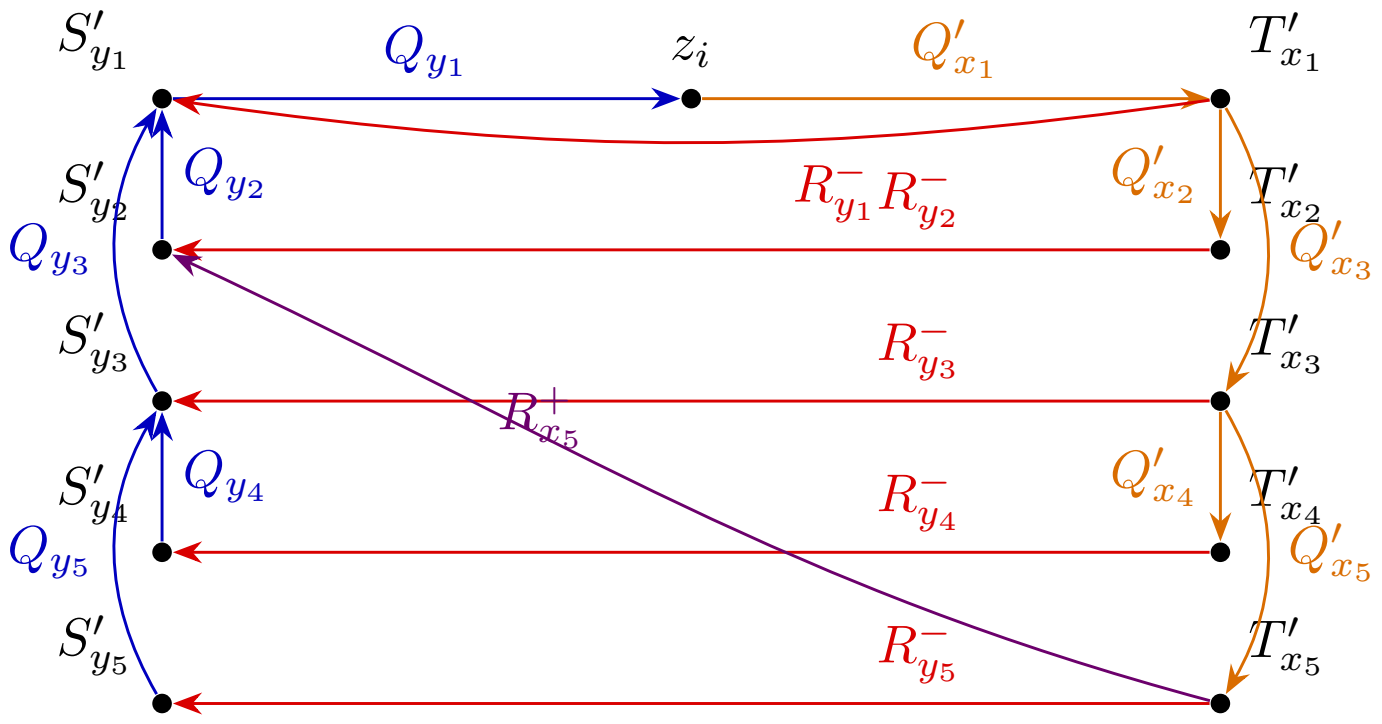

For each $i\in[p]$, let
$\mathcal R_i:=\{R_{ee}:e\in M_i\}\cup\{R_{ef}:ef\in A(G_i)\}$.
Since $|M_i|=2ac+1$ and $|A(G_i)|\le4ac$, we have $|\mathcal R_i|\le6ac+1$. Let $\mathcal M:=\bigcup_{i\in[p]}M_i$,
$S:=\{s_e:(t_e,s_e)\in\mathcal M\}$ and
$T:=\{t_e:e=(t_e,s_e)\in\mathcal M\}$.
By construction, $S\cap T=\emptyset$ and
$|S|=|T|=|\mathcal M|=(2ac+1)p=:m.$

Choose $\Gamma$ by Lemma~\ref{lem:cutmultigraph}. For each $i\in[p]$ and each $j\in N_\Gamma^+(i)\setminus\{i\}$, choose $w_{ij}\in N^+_{D_0}(t_i)\setminus Z$. By \eqref{eq:short-budget} and Lemma~\ref{hc:lem:short}(i), applied to $w_{ij}$ with $p=1$, $I_1=I_j$, $U_1=U_j^-$ and forbidden set $Z$, there exist $y_{ij}\in I_j$ and a $(w_{ij},y_{ij})$-path $P_{ij}$ of length at most $a+1$ with $\operatorname{Int}(P_{ij})\cap Z=\emptyset$. Set
\begin{equation}\label{eq:intergroup-paths}
R_{z_iS'_{y_{ij}}}:=t_iw_{ij}\circ P_{ij}.
\end{equation}
Thus $R_{z_iS'_{y_{ij}}}$ is a $(t_i,y_{ij})$-path of length at most $a+2$. Update $Z:=Z\cup\operatorname{Int}(R_{z_iS'_{y_{ij}}})$. Define the auxiliary digraph $G_0$ on $\mathcal M$ with arc set
\begin{equation}\label{eq:global-arcs}
A(G_0):=\bigcup_{i\in[p]}A(G_i)
\cup\{z_iS'_{y_{ij}}:i\in[p],\
j\in N_\Gamma^+(i)\setminus\{i\}\}.
\end{equation}
By \eqref{eq:global-arcs} and Claim~\ref{clm:local-strong}, $G_0[M_i]=G_i$ is strong for every $i\in[p]$. Moreover,
\begin{equation}\label{eq:intergroup}
S'_{y_{ij}}\in N^+_{G_0}(z_i)\cap M_j
\quad\text{for }i\in[p],\
j\in N_\Gamma^+(i)\setminus\{i\}.
\end{equation}
By \eqref{eq:expander}, $\Gamma$ is strong. Hence $G_0$ is strong. Finally, let $\mathcal R:=\{R_{ee}:e\in\mathcal M\}\cup \{R_{ef}:ef\in A(G_0)\}.$
By construction, each $R_{ef}\in\mathcal R$ is a $(t_e,s_f)$-path of length at most $2a+3$. The interiors of the paths in $\mathcal R$ are pairwise disjoint and avoid $S\cup T$. Since $|A(G_i)|\le4ac$ for every $i\in[p]$ and $|A(\Gamma)|=9p$, $|\mathcal R|=|\mathcal M|+|A(G_0)|\le(6ac+10)p.$
The number of paths constructed, including $R_v^+$ for which $x_{y_v}=v$, is at most $(6ac+10)p$. Hence, by \eqref{eq:link-budget},
\begin{equation}\label{eq:final-short-budget}
|Z|\le2(2ac+1)p+2(a+1)(6ac+10)p=L_0.
\end{equation}

\textbf{Step 2. Find a family $\mathcal P^*$ of $2k$ pairwise vertex-disjoint paths.} Initially, set $W:=Z$. For each $i\in[k]$, construct $P_i^+$ and $P_i^-$ successively. Before choosing $P_i^+$, we have $|W|\le|Z|+2(i-1)(4a+1)$. By \eqref{eq:host}, \eqref{eq:link-budget} and \eqref{eq:final-short-budget},
\begin{equation}\label{eq:lift-budget}
\delta^0(D_0)\ge\kappa(D_0)
>2(|Z|+2k(4a+1)+4a+1).
\end{equation}
Choose $x_i^+\in N_D^+(x_i)\setminus(X\cup Y\cup W)$. By \eqref{eq:lift-budget} and Lemma~\ref{lem:joint}(ii), applied in $D_0$ to $x_i^+$ and $I_1,\ldots,I_p$ with $U_j=U_j^-$ for $j\in[p]$, forbidden set $W$ and $\ell=4$, there exist $u_i\in V(D_0)\setminus W$ and an $(x_i^+,u_i)$-path $H_i^+$ in $D_0-W$ of length at most $4a$ such that
\begin{equation}\label{eq1}
|\{j\in[p]:N^+_{D_0}(u_i)\cap I_j\ne\emptyset\}|>p/2.
\end{equation}
Set $P_i^+:=x_ix_i^+\circ H_i^+$ and update $W:=W\cup V(H_i^+)$.

Next, choose $y_i^-\in N_D^-(y_i)\setminus(X\cup Y\cup W)$. By \eqref{eq:lift-budget} and the dual of Lemma~\ref{lem:joint}(ii), applied in $D_0$ to $y_i^-$ and $O_1,\ldots,O_p$ with $U_j=U_j^+$ for $j\in[p]$, forbidden set $W$ and $\ell=4$, there exist $v_i\in V(D_0)\setminus W$ and a $(v_i,y_i^-)$-path $H_i^-$ in $D_0-W$ of length at most $4a$ such that
\begin{equation}\label{eq2}
|\{j\in[p]:N^-_{D_0}(v_i)\cap O_j\ne\emptyset\}|>p/2.
\end{equation}
Set $P_i^-:=H_i^-\circ y_i^-y_i$ and update $W:=W\cup V(H_i^-)$. Let $\mathcal P^*:=\{P_i^+,P_i^-:i\in[k]\}$. By construction, the paths in $\mathcal P^*$ are pairwise vertex-disjoint, each of length at most $4a+1$, with
$V(\mathcal P^*)\cap Z=\emptyset,$ and $V(\mathcal P^*)\cap(X\cup Y)=X\cup Y.$

\textbf{Step 3. Apply Menger's theorem to obtain $m$ pairwise vertex-disjoint paths $\mathcal Q$.}
Set
$D_1:=D_0-\bigl((Z\setminus(S\cup T))\cup(V(\mathcal P^*)\setminus(X\cup Y))\bigr)$.
By \eqref{eq:lift-budget}, $\kappa(D_1)\ge \kappa(D_0)-(|Z|-2m+2k(4a+1))\ge m.$
Since $S,T\subseteq V(D_1)$ and $|S|=|T|=m$, by Theorem~\ref{hc:thm:Menger}, there exist a permutation $\sigma$ of $\mathcal M$ and $m$ pairwise vertex-disjoint paths $\mathcal Q:=\{Q_e:e\in\mathcal M\}$ such that $Q_e$ is an $(s_e,t_{\sigma(e)})$-path for every $e\in\mathcal M$.
By the definition of $D_1$,
$V(\mathcal Q)\cap Z=S\cup T,$ and $V(\mathcal Q)\cap V(\mathcal P^*)=\emptyset.$

\textbf{Step 4. Find the prescribed linkage.} Recall that, for each $i\in[k]$, $P_i^+$ is an $(x_i,u_i)$-path and $P_i^-$ is a $(v_i,y_i)$-path chosen in Step~2. It suffices to find pairwise vertex-disjoint $(u_i,v_i)$-paths $L_i$, $i\in[k]$, with $V(L_i)\cap V(\mathcal P^*)=\{u_i,v_i\}$. Then $P_i=P_i^+\circ L_i\circ P_i^-$, $i\in[k]$, are the required $(x_i,y_i)$-paths.

For each $i\in[k]$, let $J_i^+=\{j\in[p]:N^+_{D_0}(u_i)\cap I_j\ne\varnothing\}$ and $J_i^-=\{j\in[p]:N^-_{D_0}(v_i)\cap O_j\ne\varnothing\}$. For each $j\in J_i^+$, choose $r_{ij}\in M_j$ with $s_{r_{ij}}\in N^+_{D_0}(u_i)\cap I_j$. For each $j\in J_i^-$, choose $b_{ij}\in M_j$ with $t_{b_{ij}}\in N^-_{D_0}(v_i)\cap O_j$ and set $\ell_{ij}=\sigma^{-1}(b_{ij})$. Set $A_i=\{r_{ij}:j\in J_i^+\}$ and $B_i=\{\ell_{ij}:j\in J_i^-\}$. By \eqref{eq1} and \eqref{eq2}, $|A_i|=|J_i^+|>p/2$ and $|B_i|=|J_i^-|>p/2$. By construction, $u_is_e\in A(D_0)$ for every $e\in A_i$ and $t_{\sigma(f)}v_i\in A(D_0)$ for every $f\in B_i$. Also, $|A_i\cap M_j|\le1$ and $|\sigma(B_i)\cap M_j|\le1$ for every $j\in[p]$.

Define $G$ by $V(G)=\mathcal M$ and $A(G)=\{ef:e,f\in\mathcal M,\ e\ne f,\ R_{\sigma(e),f}\in\mathcal R\}$. By the definition of $G_0$ and since $R_{ee}\in\mathcal R$ for every $e\in\mathcal M$,
\begin{equation}\label{eq:perm}
 ef\in A(G)\quad\Longleftrightarrow\quad e\ne f\ \text{ and }\ (\sigma(e)=f\ \text{ or }\ \sigma(e)f\in A(G_0)).
\end{equation}

\begin{claim}\label{lem:perm}
For each $i\in[k]$ and each $R\subseteq\mathcal M$ with $|R|\le p/46$, the digraph $G-R$ contains an $(A_i\setminus R,B_i\setminus R)$-path of order at most $q$.
\end{claim}
\begin{proof}
Fix $i\in[k]$ and $R\subseteq\mathcal M$ with $|R|\le p/46$. Let $A=A_i\setminus R$ and $B=B_i\setminus R$. By the choice of $A_i$ and $B_i$,
\begin{equation}\label{eq:spread}
 \min\{|A|,|B|\}\ge p/2-|R|,\qquad \max\{|A\cap M_j|,|\sigma(B)\cap M_j|\}\le1\quad\text{for every }j\in[p].
\end{equation}
For $U\subseteq\mathcal M$, let $H_U=\{j\in[p]:z_j\in U\}$ and $C_U=\{j\in[p]:0<|M_j\cap U|<|M_j|\}$. For each $j\in C_U$, since $G_0\ind{M_j}$ is strong, there exists an arc $ef\in(M_j\cap U,M_j\setminus U)_{G_0}$. Thus $f\in M_j\cap N^+_{G_0}(U)$. Since the sets $M_j$, $j\in[p]$, are pairwise disjoint, $|C_U|\le |N^+_{G_0}(U)|$.

For every arc $jh\in(H_U,[p]\setminus H_U)_\Gamma$, we have $z_j\in U$ and $z_h\notin U$. If $h\in C_U$, then $M_h\cap N^+_{G_0}(U)\ne\varnothing$. Otherwise, $M_h\cap U=\varnothing$ and $N^+_{G_0}(z_j)\cap M_h\ne\varnothing$ by the construction of $G_0$. Thus $M_h\cap N^+_{G_0}(U)\ne\varnothing$ in either case. Since the sets $M_j$ are pairwise disjoint and every vertex of $\Gamma$ has in-degree nine (counting multiplicities), $d^+_\Gamma(H_U)\le9|N^+_{G_0}(U)|$. By Lemma~\ref{lem:cutmultigraph},
\begin{equation}\label{eq:groupcut}
 |C_U|\le |N^+_{G_0}(U)|,\qquad \min\{|H_U|,p-|H_U|\}\le9|N^+_{G_0}(U)|.
\end{equation}
Let $A\subseteq W\subseteq\mathcal M\setminus(R\cup B)$. Set $U=\sigma(W)$ and $\Delta=|N^+_{G-R}(W)|+|R|$. By \eqref{eq:perm}, for every $w\in W$, $\{\sigma(w)\}\cup N^+_{G_0}(\sigma(w))\subseteq W\cup R\cup N^+_{G-R}(W)$. Hence $(U\cup N^+_{G_0}(U))\setminus W\subseteq R\cup N^+_{G-R}(W)$. Since $|U|=|W|$ and $U\cap N^+_{G_0}(U)=\varnothing$, we have $|N^+_{G_0}(U)|\le |(U\cup N^+_{G_0}(U))\setminus W|\le\Delta$. Also, $|U\setminus W|\le\Delta$. Thus
\begin{equation}\label{eq:transfer}
 |N^+_{G_0}(U)|\le\Delta,\qquad |W\setminus U|=|U\setminus W|\le\Delta.
\end{equation}

By \eqref{eq:groupcut} and \eqref{eq:transfer}, $|C_U|\le\Delta$. Since $A\subseteq W$, we have $|A\setminus U|\le\Delta$. By \eqref{eq:spread}, each $M_j$ contains at most one element of $A$. Since $M_j\subseteq U$ whenever $M_j\cap A\cap U\ne\varnothing$ and $j\notin C_U$, we have $|H_U|\ge|A\cap U|-|C_U|\ge p/2-|R|-2\Delta$. Since $W\cap B=\varnothing$, $\sigma(B)\cap U=\varnothing$. By \eqref{eq:spread}, each $M_j$ contains at most one element of $\sigma(B)$. Since $M_j\cap U=\varnothing$ whenever $M_j\cap\sigma(B)\ne\varnothing$ and $j\notin C_U$, we have $p-|H_U|\ge|\sigma(B)|-|C_U|\ge p/2-|R|-\Delta$. By \eqref{eq:groupcut} and \eqref{eq:transfer}, $p/2-|R|-2\Delta\le\min\{|H_U|,p-|H_U|\}\le9\Delta$. Since $\Delta=|N^+_{G-R}(W)|+|R|$ and $|R|\le p/46$,
\begin{equation}\label{eq:gain}
 |N^+_{G-R}(W)|\ge(p/2-12|R|)/11\ge p/46.
\end{equation}

Set $W_0=A$ and $W_{h+1}=W_h\cup N^+_{G-R}(W_h)$ for each integer $h\ge0$. If $W_{q-1}\cap B=\varnothing$, then $A\subseteq W_h\subseteq\mathcal M\setminus(R\cup B)$ for every $0\le h<q-1$. By \eqref{eq:gain}, $|W_{q-1}|\ge |A|+(q-1)p/46=|A|+m>m$ by \eqref{eq:q}, a contradiction. Thus $W_{q-1}\cap B\ne\varnothing$. Choose a shortest path $W^*$ from $A$ to $B$ in $G-R$. Then $|V(W^*)|\le q$ and $W^*$ is an $(A,B)$-path (of order one if $A\cap B\ne\varnothing$).
\end{proof}

\begin{figure}[htbp]
\centering
\begin{tikzpicture}[
 x=1cm,y=1cm,font=\small,
 vertex/.style={circle,fill=black,inner sep=0pt,minimum size=3.2pt,outer sep=0pt},
 openvertex/.style={circle,draw=black,fill=white,line width=.45pt,inner sep=0pt,minimum size=3.2pt,outer sep=0pt},
 group/.style={draw=black!60,line width=.45pt,rounded corners=1.2pt},
 arc/.style={-{Stealth[length=1.65mm,width=1.15mm]},line width=.55pt,shorten >=.7pt,shorten <=.7pt},
 longpath/.style={arc,line width=.85pt},
 shortpath/.style={arc,densely dashed,line width=.65pt},
 lab/.style={font=\footnotesize,inner sep=1pt,fill=white},
 panel/.style={font=\small,inner sep=0pt}]
\begin{scope}
  \path[use as bounding box] (0,-.75) rectangle (7.65,5.15);
  \node[vertex,label={[lab]above:$u_i$}] (u) at (3.825,4.80) {};
  \node[vertex,label={[lab]below:$v_i$}] (v) at (3.825,.38) {};
  \foreach \j in {1,...,5}{
    \pgfmathsetmacro{\x}{.825+1.5*(\j-1)}
    \draw[group] (\x-.65,1.35) rectangle (\x+.65,3.85);
    \node[lab] at (\x,2.60) {$M_{\j}$};
    \node[lab] at (\x,3.17) {$I_{\j}$};
    \node[lab] at (\x,2.03) {$O_{\j}$};
    \foreach \h in {1,2,3}{
      \pgfmathsetmacro{\xx}{\x+.34*(\h-2)}
      \node[openvertex] (s\j\h) at (\xx,3.60) {};
      \node[openvertex] (t\j\h) at (\xx,1.60) {};
    }
  }
  \foreach \j in {1,3,5}{\draw[arc] (u)--(s\j2);\node[vertex] at (s\j2) {};}
  \foreach \j in {2,3,4}{\draw[arc] (t\j2)--(v);\node[vertex] at (t\j2) {};}
  \node[lab] at (1.85,4.43) {$u_is_{r_{ij}}$};
  \node[lab] at (5.72,.75) {$t_{b_{ij}}v_i$};
  \node[lab] at (3.825,-.18) {$J_i^+=\{1,3,5\},\quad J_i^-=\{2,3,4\}$};
  \node[panel] at (3.825,-.67) {(a) The choices of out-neighbours and in-neighbours};
\end{scope}
\begin{scope}[xshift=8.05cm]
  \path[use as bounding box] (0,-.75) rectangle (7.65,5.15);
  \node[lab,anchor=west] at (.05,4.85) {$G-R_i$};
  \node[vertex,label={[lab]above:$e_0\in A_i$}] (e0) at (1.35,4.34) {};
  \node[vertex,label={[lab]above:$e_1$}] (e1) at (3.825,4.34) {};
  \node[vertex,label={[lab]above:$e_2\in B_i$}] (e2) at (6.3,4.34) {};
  \draw[arc] (e0)--(e1);
  \draw[arc] (e1)--(e2);
  \node[lab] at (3.825,3.94) {$W_i=e_0e_1e_2,\quad |V(W_i)|\le q$};
  \draw[-{Stealth[length=1.6mm,width=1.1mm]},line width=.45pt,black!70] (3.825,3.68)--(3.825,3.36);
  \node[lab,anchor=west] at (.05,3.52) {$D_0$};
  \node[vertex,label={[lab]above:$s_{e_0}$}] (s0) at (1.45,2.93) {};
  \node[vertex,label={[lab]above:$t_{\sigma(e_0)}$}] (t0) at (6.2,2.93) {};
  \node[vertex,label={[lab]below:$s_{e_1}$}] (s1) at (6.2,1.77) {};
  \node[vertex,label={[lab]above:$t_{\sigma(e_1)}$}] (t1) at (1.45,1.77) {};
  \node[vertex,label={[lab]below:$s_{e_2}$}] (s2) at (1.45,.61) {};
  \node[vertex,label={[lab]below:$t_{\sigma(e_2)}$}] (t2) at (6.2,.61) {};
  \node[vertex,label={[lab]above:$u_i$}] (u2) at (.25,2.93) {};
  \node[vertex,label={[lab]above:$v_i$}] (v2) at (7.4,.61) {};
  \draw[arc] (u2)--(s0);
  \draw[longpath] (s0)--node[lab,above] {$Q_{e_0}$} (t0);
  \draw[shortpath] (t0)--node[lab,left] {$R_{\sigma(e_0),e_1}$} (s1);
  \draw[longpath] (s1)--node[lab,above] {$Q_{e_1}$} (t1);
  \draw[shortpath] (t1)--node[lab,right] {$R_{\sigma(e_1),e_2}$} (s2);
  \draw[longpath] (s2)--node[lab,above] {$Q_{e_2}$} (t2);
  \draw[arc] (t2)--(v2);
  \node[lab] at (3.825,-.18) {$L_i:u_i\leadsto v_i$};
  \node[panel] at (3.825,-.67) {(b) Lifting an auxiliary path};
\end{scope}
\end{tikzpicture}
\caption{{(a) Selected endpoints associated with five groups $M_j$, with $\ell_{ij}=\sigma^{-1}(b_{ij})$. (b) An $(A_i\setminus R_i,B_i\setminus R_i)$-path $W_i$ in $G-R_i$ and the corresponding $(u_i,v_i)$-path $L_i$ in $D_0$. Thick solid, dashed and thin solid arrows represent long paths, short paths and arcs, respectively.}}
\label{fig:step4-linkage}
\end{figure}
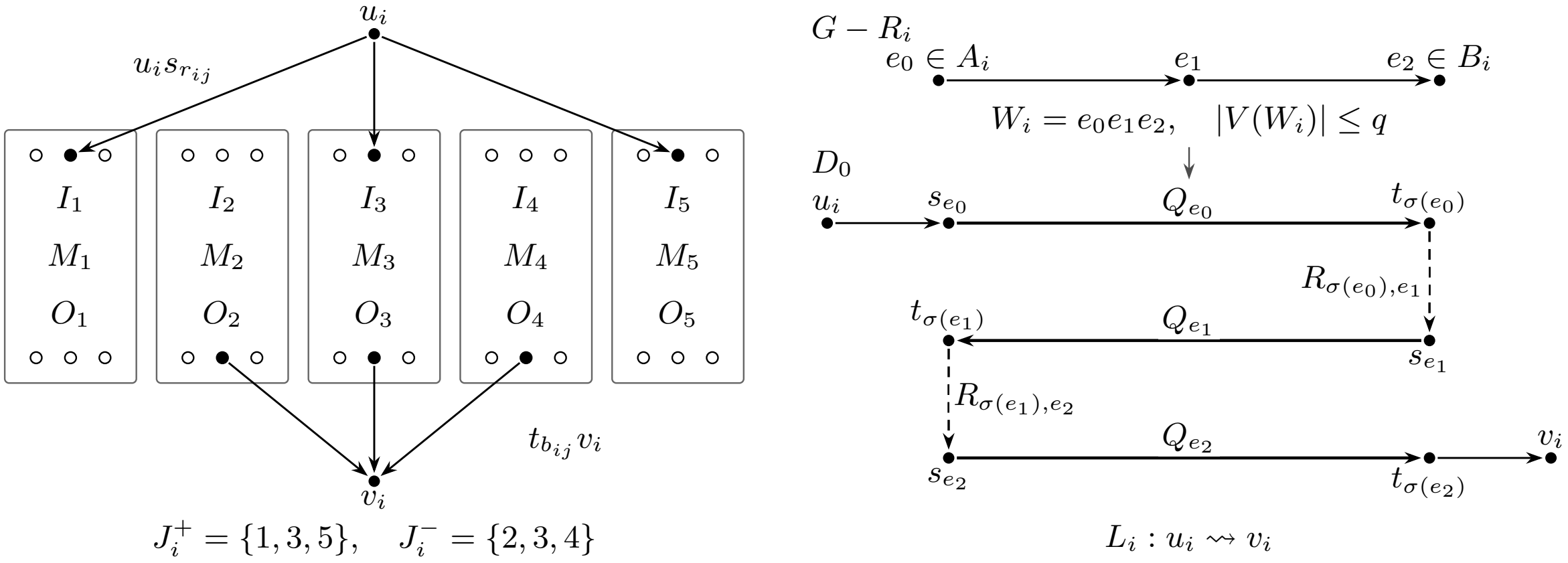

For each $i\in[k]$ in increasing order, set $R_i=\bigcup_{j\in[i-1]}V(W_j)$. Since $|R_i|\le(i-1)q<qk=p/46$ by \eqref{eq:q}, Claim~\ref{lem:perm} yields an $(A_i\setminus R_i,B_i\setminus R_i)$-path $W_i$ of order at most $q$ in $G-R_i$. Thus $W_1,\ldots,W_k$ are pairwise vertex-disjoint. For each $i\in[k]$, write $W_i=e_0\cdots e_d$, where $e_0\in A_i\setminus R_i$ and $e_d\in B_i\setminus R_i$. By the definition of $G$, $R_{\sigma(e_{j-1}),e_j}\in\mathcal R$ for every $j\in[d]$. By the choice of $A_i$ and $B_i$, $u_is_{e_0},t_{\sigma(e_d)}v_i\in A(D_0)$. Define the $(u_i,v_i)$-walk
\[
L_i=u_is_{e_0}\circ Q_{e_0}\circ R_{\sigma(e_0),e_1}\circ Q_{e_1}\circ\cdots\circ R_{\sigma(e_{d-1}),e_d}\circ Q_{e_d}\circ t_{\sigma(e_d)}v_i.
\]
For $d=0$, let $L_i=u_is_{e_0}\circ Q_{e_0}\circ t_{\sigma(e_0)}v_i$. Set $P_i=P_i^+\circ L_i\circ P_i^-$. {Since the $W_i$ are disjoint, $\sigma$ is a permutation and the interiors of the short paths avoid $S\cup T$ and are pairwise disjoint, the $L_i$ are disjoint paths. By the choice of $D_1$ and $Z$, $V(L_i)\cap V(\mathcal P^*)=\{u_i,v_i\}$.} See Figure~\ref{fig:step4-linkage}. Hence $P_1,\ldots,P_k$ are the required pairwise vertex-disjoint paths.
\end{proof}

\section{Proof of Theorem~\ref{thm:hamilton-packing}}\label{sec:packing}

\subsection{Auxiliary lemmas}

 Following Pokrovskiy~\cite[Sections~1 and~2]{Pok2017}, we construct a \textbf{linkage structure}.

\begin{lemma}\label{hc:lem:system}
Let $a$ be a positive integer and let $c$ be as in Lemma~\ref{lem:weighted}. Set
\begin{equation}\label{eq:localbudget}
\begin{aligned}
{h}&=2(2ac+6)+2(a+1)(4ac+10), \ \ {C}=2\bigl(h+2ac(ac+2)+16(a+1)^2a^2c^2+a+1\bigr)+1.
\end{aligned}
\end{equation}
Suppose that $\alpha(D)\le a$ and $\kappa(D)\ge C$.
Then there exist an almost out-dominating set $O$
of size $ac$ in $D$, an almost in-dominating set
$I$ of size $ac$ in $D-O$, a set
$Z\subseteq V(D)$ with $|Z|\le h$,  and a set $M$ of ordered pairs $e=(t_e,s_e)$.
Let ${T}:=\{t_e:e\in M\}$ and ${S}:=\{s_e:e\in M\}$. Then $T\cup S\subseteq Z$, $T\cap S=\emptyset$ and $|T|=|S|=|M|$. There exist a special pair $(t_0,s_0)\in M$, a cyclic permutation ${\pi}$ of $M$,
and a family {$\mathcal R$} of $(t_e,s_f)$-paths $R_{ef}$
in $D\ind{Z}$ whose interiors are pairwise disjoint
and contained in $Z\setminus(T\cup S)$ such that
\begin{enumerate}[label=\textup{(\arabic*)},itemsep=0pt,topsep=2pt,partopsep=0pt]
\item $O\subseteq T$, $I\subseteq S$,
$|\{t_e,s_e\}\cap(O\cup I)|\le1$ for every
$e\in M$, and
$\{t_0,s_0\}\cap(O\cup I)=\emptyset$.

\item The family contains $R_{ee}$ for every
$e\in M$.
\item Let $Q_g$, $g\in M$, be pairwise vertex-disjoint $(s_g,t_{\pi(g)})$-paths in $D$ whose interiors avoid $Z$. Then $\bigcup_{g\in M}Q_g\cup\bigcup_{g\ne0}R_{gg}$ is an $(s_0,t_0)$-path. For every $t_e\in O$ and $s_f\in I$, there exist an $(s_0,t_e)$-path $P_1$, an $(s_f,t_0)$-path $P_2$, an $(s_0,t_0)$-path $P_3$ and an $(s_f,t_e)$-path $P_4$ such that
\begin{equation}\label{eq:twopairs}
V(P_1)\cap V(P_2)=V(P_3)\cap V(P_4)=\emptyset.
\end{equation}
Each $P_i$, $i\in[4]$, is a concatenation of paths from $\{Q_g:g\in M\}\cup\mathcal R$. For every $g\in M$, $Q_g$ is a subpath of either $P_1$ or $P_2$ and a subpath of either $P_3$ or $P_4$.
\end{enumerate}
\end{lemma}

\begin{proof}
By Lemma~\ref{lem:weighted} and its dual, choose an almost out-dominating set $O$ of size $ac$ in $D$ and an almost in-dominating set $I$ of size $ac$ in $D-O$. Since $\delta^0(D)\ge\kappa(D)\ge C>2ac+2$, choose two vertex-disjoint arcs $R_{00}=t_0s_0$ and $R_{zz}=t_zs_z$ in $D-(O\cup I)$. Set $0:=(t_0,s_0)$ and $z:=(t_z,s_z)$.

By the definition of $C$ and since $ac\ge12$, \eqref{eq:treebudget} holds whenever $|Z_0|\le h+(4a+5)a^2c^2$. Set $Z_0:=O\cup I\cup\{t_0,s_0,t_z,s_z\}$. Since $|Z_0|=2ac+4<h$, by Lemma~\ref{lem:treepairs}, applied to $I$ and $s_z$ with $U=O$ and forbidden set $Z_0$, we obtain an undirected tree $T_I$ on $I$ rooted at $s_{f_*}$ and a set $M_I$ of $ac$ ordered pairs $f=(t_f,s_f)$ with $s_f\in I$ and $t_f\in V(D)\setminus Z_0$. Let $R_{ff}$ be the $(t_f,s_f)$-path for each $f\in M_I$, let $R_{fg}$ be the $(t_f,s_g)$-path for each $f\in M_I\setminus\{f_*\}$, where $s_g=\operatorname{par}(s_f)$, and let $R_{f_*z}$ be the $(t_{f_*},s_z)$-path. Let $\mathcal R$ consist of these $2ac$ paths and $R_{00},R_{zz}$. Update {$Z_0:=Z_0\cup\bigcup_{R\in\mathcal R}V(R)$}. Since each path has at most $2(a+1)$ internal vertices, $|Z_0|\le2ac+4+ac+4(a+1)ac<h$.

By the dual of Lemma~\ref{lem:treepairs}, applied to $O$ and $t_z$ with $U=\emptyset$ and forbidden set $Z_0$, we obtain an undirected tree $T_O$ on $O$ rooted at $t_{e_*}$ and a set $M_O$ of $ac$ ordered pairs $e=(t_e,s_e)$ with $t_e\in O$ and $s_e\in V(D)\setminus Z_0$. Let $R_{ee}$ be the $(t_e,s_e)$-path for each $e\in M_O$, let $R_{ge}$ be the $(t_g,s_e)$-path for each $e\in M_O\setminus\{e_*\}$, where $t_g=\operatorname{par}(t_e)$, and let $R_{ze_*}$ be the $(t_z,s_{e_*})$-path. Add these $2ac$ paths to $\mathcal R$.

Define an auxiliary digraph $H$ by $V(H)=M_I\cup M_O\cup\{z\}$ and
\[
\begin{aligned}
A(H)={}&\{fg:f,g\in M_I,\ f\ne f_*,\
s_g=\operatorname{par}(s_f)\}\cup\{f_*z,ze_*\}\\
&\cup\{ge:e,g\in M_O,\ e\ne e_*,\
t_g=\operatorname{par}(t_e)\}.
\end{aligned}
\]
By construction, for every $f\in M_I$ and $e\in M_O$, there is a unique $(f,e)$-path in $H$,
\begin{equation}\label{eq:sharedchain}
f=w_1,\ldots,w_j=z,\ldots,w_s=e,
\qquad 1<j<s,
\end{equation}
and $R_{w_i,w_{i+1}}\in\mathcal R$ for every $i\in[s-1]$.

A \textbf{switch} consists of four distinct vertices $t_1,t_2,s_1,s_2$ and four $(t_i,s_j)$-paths $R_{ij}$, $i,j\in[2]$, of length at most $2a+3$, whose interiors are pairwise disjoint and avoid $\{t_1,t_2,s_1,s_2\}$.

\begin{claim}\label{lem:switch}
For every $X\subseteq V(D)$ with $|X|\le h$, $D-X$ contains a switch.
\end{claim}
\begin{proof}
Since $|V(D)|>C>h+ac$, choose an almost in-dominating set $I'$ of size $ac$ in $D-X$ by Lemma~\ref{lem:weighted}, and choose $u\in V(D)\setminus(X\cup I')$. Initially, set $Z_0:=X\cup I'\cup\{u\}$. Apply Lemma~\ref{lem:treepairs} successively $ac$ times with $U=X$, $I=I'$ and $s=u$. At the $b$th application, denote the resulting tree and paths by $T_b$ and $P_{b,v},Q_{b,v}$, $v\in I'$, respectively, and update $Z_0:=Z_0\cup\bigcup_{v\in I'}(V(P_{b,v})\cup V(Q_{b,v}))$. Each application adds at most $ac+4(a+1)ac=(4a+5)ac$ vertices to $Z_0$. Thus, before the $b$th application, $|Z_0|\le h+ac+1+(b-1)(4a+5)ac\le h+(4a+5)a^2c^2$, so \eqref{eq:treebudget} holds.

Since $\sum_{b\in[ac]}|E(T_b)|=ac(ac-1)>\binom{ac}{2}$, two of these trees, say $T_1,T_2$, have a common edge $s_1s_2$. For each $b\in[2]$, by the construction of $T_b$, there exist two paths $R_{b1},R_{b2}$ from a common initial vertex $t_b$ to $s_1,s_2$, respectively. By the updates of $Z_0$ and Lemma~\ref{lem:treepairs}(iii), these four paths form a switch in $D-X$.
\end{proof}

Set $X:=\bigcup_{R\in\mathcal R}V(R)$. Since $|X|\le2(2ac+2)+2(a+1)(4ac+2)<h$, by Claim~\ref{lem:switch}, choose a switch in $D-X$ with ordered pairs $A=(t_A,s_A)$ and $B=(t_B,s_B)$ and paths $R_{gh}$, $g,h\in\{A,B\}$. Add these four paths to $\mathcal R$ and update $X:=\bigcup_{R\in\mathcal R}V(R)$.

Since $|X|\le2(2ac+4)+2(a+1)(4ac+6)<h$, by Claim~\ref{lem:switch}, choose another switch in $D-X$ with ordered pairs $A'=(t_{A'},s_{A'})$ and $B'=(t_{B'},s_{B'})$ and paths $R_{gh}$, $g,h\in\{A',B'\}$. Add these four paths to $\mathcal R$. Set $M:=M_I\cup M_O\cup\{0,z,A,B,A',B'\}$, $Z:=\bigcup_{R\in\mathcal R}V(R)$, $T:=\{t_g:g\in M\}$ and $S:=\{s_g:g\in M\}$. By construction, $T\cap S=\emptyset$, $|T|=|S|=|M|=2ac+6$, and the interiors of the paths in $\mathcal R$ are pairwise disjoint and contained in $Z\setminus(T\cup S)$. Since $|\mathcal R|=4ac+10$, we have $|Z|\le2|M|+2(a+1)|\mathcal R|=h$. Moreover, $O\subseteq T$, $I\subseteq S$, $|\{t_g,s_g\}\cap(O\cup I)|\le1$ for every $g\in M$, and $\{t_0,s_0\}\cap(O\cup I)=\emptyset$. This proves (1) and (2). Order $M_I=\{f_1,\ldots,f_{ac}\}$ so that each child precedes its parent in $T_I$, and order $M_O=\{e_1,\ldots,e_{ac}\}$ so that each parent precedes its children in $T_O$. Define the cyclic permutation
\begin{equation}\label{eq:cyclicorder}
\pi=(A'\ 0\ B'\ f_1\ \cdots\ f_{ac}\
A\ z\ B\ e_1\ \cdots\ e_{ac}).
\end{equation}

Fix the paths $Q_g$, $g\in M$, as in (3). Since $R_{gg}\circ Q_g$ is a $(t_g,t_{\pi(g)})$-path for every $g\in M$, $\pi$ is cyclic, and these paths meet only at their prescribed ends, $C_0:=\bigcup_{g\in M}(R_{gg}\circ Q_g)$ is a cycle. Since $R_{00}=t_0s_0$, $C_0-t_0s_0$ is the required $(s_0,t_0)$-path. Fix $t_e\in O$ and $s_f\in I$, and let $f=w_1,\ldots,w_s=e$ be the path in \eqref{eq:sharedchain}. By \eqref{eq:cyclicorder}, $t_{w_1},\ldots,t_{w_s}$ occur in this cyclic order on $C_0$. Set $w_{s+1}:=w_1$. For each $i\in[s]$, let $J_i$ be the $(s_{w_i},t_{w_{i+1}})$-subpath of $C_0$. The paths $J_1,\ldots,J_s$ are pairwise vertex-disjoint and together contain every $Q_g$, since only the short paths $R_{w_iw_i}$, $i\in[s]$, are omitted.

Set $J_0:=J_s$ and $L_i:=R_{w_i,w_{i+1}}$ for $i\in[s-1]$. Let $H_0:=\bigcup_{i\in[s]}J_i\cup\bigcup_{i\in[s-1]}L_i$. For each $i\in[s-1]$, $L_i$ joins the terminal vertex of $J_{i-1}$ to the initial vertex of $J_{i+1}$, and the interiors of the $L_i$ are pairwise disjoint and avoid all $J_k$. If $s$ is odd, $H_0$ is the $(s_f,t_e)$-path
\[
P:=J_1\circ L_2\circ J_3\circ\cdots\circ
L_{s-1}\circ J_s\circ L_1\circ J_2\circ
L_3\circ\cdots\circ J_{s-1}.
\]
{If $s$ is even, we proceed as follows.} Then $H_0=P^{\rm odd}\cup C^{\rm even}$, where $P^{\rm odd}=J_1\circ L_2\circ J_3\circ\cdots\circ J_{s-1}$ is an $(s_f,t_e)$-path and $C^{\rm even}=J_2\circ L_3\circ J_4\circ\cdots\circ J_s\circ L_1$ is a cycle. By \eqref{eq:cyclicorder} and since $w_j=z$, we have $R_{AA}\subseteq J_{j-1}$ and $R_{BB}\subseteq J_j$. Since $j-1$ and $j$ have different parities, one of these paths lies on $P^{\rm odd}$ and the other lies on $C^{\rm even}$. Let $\{g,g'\}=\{A,B\}$ such that $R_{gg}\subseteq P^{\rm odd}$ and $R_{g'g'}\subseteq C^{\rm even}$. Replacing $R_{gg}$ in $P^{\rm odd}$ by $R_{gg'}\circ C^{\rm even}[s_{g'},t_{g'}]\circ R_{g'g}$ yields an $(s_f,t_e)$-path $P$. {This completes the even case.} In both cases, $P$ contains every $Q_g$, $g\in M$, since only short paths are omitted or replaced. By \eqref{eq:cyclicorder}, $A',0,B'$ occur consecutively between $e$ and $f$ in $\pi$. Thus $R_{A'A'},Q_{A'},R_{00},Q_0,R_{B'B'}$ occur consecutively on $J_s$ and remain unchanged on $P$. Set $P_L:=P[s_f,t_{A'}]$ and $P_R:=P[s_{B'},t_e]$. Hence
\[
P=P_L\circ R_{A'A'}\circ Q_{A'}\circ R_{00}
\circ Q_0\circ R_{B'B'}\circ P_R.
\]

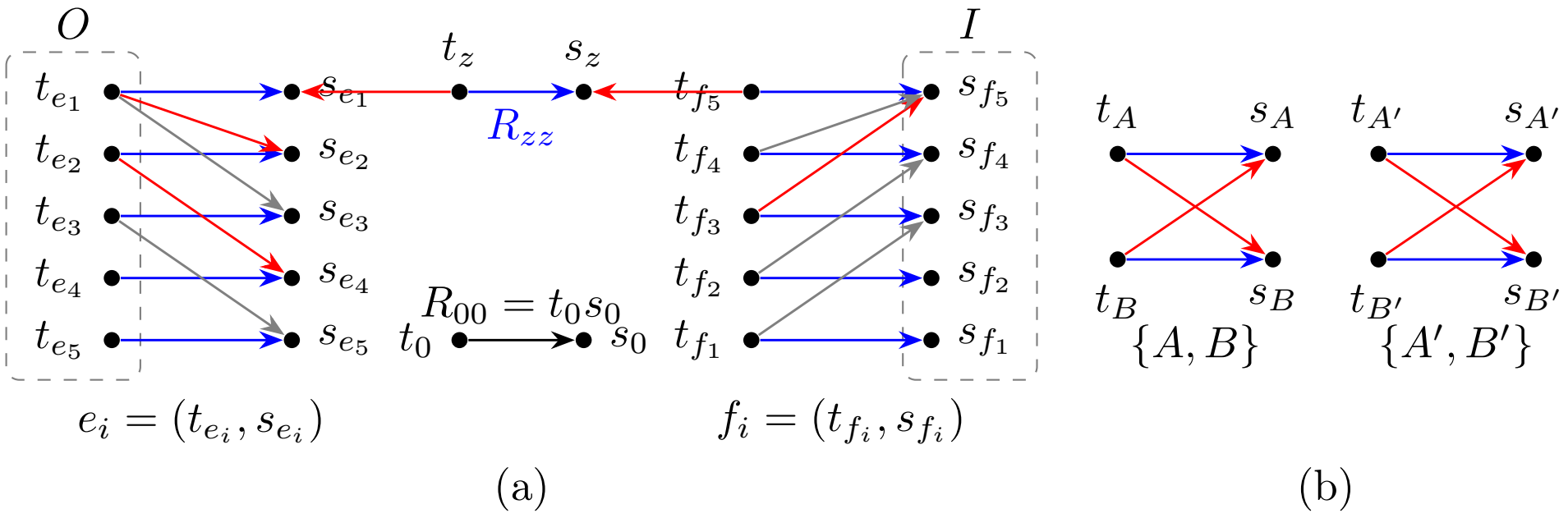
\begin{figure}[htbp]
\centering
\begin{tikzpicture}[
    >=Stealth,
    font=\small,
    pt/.style={circle,fill=black,inner sep=1.3pt},
    base/.style={->,blue,line width=.55pt},
    cross/.style={->,red,line width=.55pt},
    other/.style={->,gray,line width=.55pt},
    arc/.style={->,black,line width=.55pt},
    boundary/.style={draw=gray,dashed,rounded corners=3pt}
]

\draw[boundary] (-.85,.32) rectangle (.23,-2.32);
\draw[boundary] (6.37,.32) rectangle (7.45,-2.32);

\node at (-.31,.55) {$O$};
\node at (6.91,.55) {$I$};

\foreach \i in {1,...,5}{
    \node[pt,label=left:$t_{e_{\i}}$]
        (te\i) at (0,{-.5*(\i-1)}) {};
    \node[pt,label=right:$s_{e_{\i}}$]
        (se\i) at (1.45,{-.5*(\i-1)}) {};
    \draw[base] (te\i)--(se\i);
}

\draw[cross] (te1)--(se2);
\draw[cross] (te2)--(se4);
\draw[other] (te1)--(se3);
\draw[other] (te3)--(se5);

\node at (.72,-2.65)
    {$e_i=(t_{e_i},s_{e_i})$};

\node[pt,label=above:$t_z$] (tz) at (2.8,0) {};
\node[pt,label=above:$s_z$] (sz) at (3.8,0) {};
\draw[base] (tz)--node[below] {$R_{zz}$} (sz);

\foreach \i in {1,...,5}{
    \node[pt,label=left:$t_{f_{\i}}$]
        (tf\i) at (5.15,{-.5*(5-\i)}) {};
    \node[pt,label=right:$s_{f_{\i}}$]
        (sf\i) at (6.6,{-.5*(5-\i)}) {};
    \draw[base] (tf\i)--(sf\i);
}

\draw[cross] (tf3)--(sf5);
\draw[other] (tf4)--(sf5);
\draw[other] (tf2)--(sf4);
\draw[other] (tf1)--(sf3);

\node at (5.87,-2.65)
    {$f_i=(t_{f_i},s_{f_i})$};

\draw[cross] (tf5)--(sz);
\draw[cross] (tz)--(se1);

\node[pt,label=left:$t_0$] (t0) at (2.8,-2) {};
\node[pt,label=right:$s_0$] (s0) at (3.8,-2) {};
\draw[arc] (t0)--node[above] {$R_{00}=t_0s_0$} (s0);

\node at (3.3,-3.2) {(a)};

\begin{scope}[xshift=8.1cm,yshift=-.5cm]

\node[pt,label=above:$t_A$] (tA) at (0,0) {};
\node[pt,label=above:$s_A$] (sA) at (1.25,0) {};
\node[pt,label=below:$t_B$] (tB) at (0,-.85) {};
\node[pt,label=below:$s_B$] (sB) at (1.25,-.85) {};

\draw[base] (tA)--(sA);
\draw[base] (tB)--(sB);
\draw[cross] (tA)--(sB);
\draw[cross] (tB)--(sA);

\node at (.625,-1.55) {$\{A,B\}$};

\begin{scope}[xshift=2.1cm]
\node[pt,label=above:$t_{A'}$] (tAp) at (0,0) {};
\node[pt,label=above:$s_{A'}$] (sAp) at (1.25,0) {};
\node[pt,label=below:$t_{B'}$] (tBp) at (0,-.85) {};
\node[pt,label=below:$s_{B'}$] (sBp) at (1.25,-.85) {};

\draw[base] (tAp)--(sAp);
\draw[base] (tBp)--(sBp);
\draw[cross] (tAp)--(sBp);
\draw[cross] (tBp)--(sAp);

\node at (.625,-1.55) {$\{A',B'\}$};
\end{scope}

\end{scope}

\node at (9.775,-3.2) {(b)};

\end{tikzpicture}
\caption{The construction and two switches.}
\label{fig:system}
\end{figure}

By omitting $R_{00}$, we obtain the $(s_0,t_e)$-path $P_1:=Q_0\circ R_{B'B'}\circ P_R$ and the $(s_f,t_0)$-path $P_2:=P_L\circ R_{A'A'}\circ Q_{A'}$. By the construction of the switch on $\{A',B'\}$, replacing $R_{A'A'},R_{B'B'}$ with $R_{A'B'},R_{B'A'}$, respectively, gives the $(s_0,t_0)$-path $P_3:=Q_0\circ R_{B'A'}\circ Q_{A'}$ and the $(s_f,t_e)$-path $P_4:=P_L\circ R_{A'B'}\circ P_R$. By construction, $V(P_1)\cap V(P_2)=V(P_3)\cap V(P_4)=\emptyset$, and each $P_i$, $i\in[4]$, is a concatenation of paths from $\{Q_g:g\in M\}\cup\mathcal R$. Since only short paths are omitted or replaced, every $Q_g$, $g\in M$, is a subpath of either $P_1$ or $P_2$ and a subpath of either $P_3$ or $P_4$. This proves (3).
\end{proof}

\begin{lemma}\label{lem:compress}
Let $H$ be a digraph, let $\mathcal P$ be a path-factor of $H$ and let $B\subseteq V(H)$. Let $\mathcal L$ consist of the maximal initial subpaths in $B$ of the paths in $\mathcal P$ starting in $B$, and set $X=\bigcup_{L\in\mathcal L}V(L)$. Then $H$ has a path-factor $\mathcal Q$ such that
\begin{enumerate}[label=\textup{(\arabic*)},itemsep=0pt,topsep=2pt,partopsep=0pt]
\item $|\mathcal Q|\le|\mathcal P|$ and $|i(\mathcal Q)\cap B|\le\alpha(H\ind{B})$;
\item $i(\mathcal Q)\cap B\subseteq i(\mathcal P)$ and $t(\mathcal Q)\subseteq t(\mathcal P)$;
\item $A(\mathcal Q)\setminus A(\mathcal P)\subseteq A(H\ind{X})$ and $A(\mathcal P)\setminus A(\mathcal Q)\subseteq\{xy\in A(\mathcal P):x\in X\}$.
\end{enumerate}
The dual assertion holds.
\end{lemma}

\begin{proof}
If $\mathcal L=\emptyset$, take $\mathcal Q=\mathcal P$. Otherwise, by successive applications of Lemma~\ref{lem:bondy} in $H\ind{X}$, we obtain a path-factor $\mathcal L'$ of $H\ind{X}$ such that $|\mathcal L'|\le\alpha(H\ind{X})\le\alpha(H\ind{B})$, $i(\mathcal L')\subseteq i(\mathcal L)$ and $t(\mathcal L')\subseteq t(\mathcal L)$. Replace the paths in $\mathcal L$ by those in $\mathcal L'$ and delete each arc $xy\in A(\mathcal P)$ with $x\in X$, $y\notin X$ and $x\notin t(\mathcal L')$. Denote the resulting path-factor of $H$ by $\mathcal Q$. Since every deleted arc from $X$ to $V(H)\setminus X$ has its terminal vertex outside $B$, we have $i(\mathcal Q)\cap B=i(\mathcal L')\subseteq i(\mathcal P)$ and $|i(\mathcal Q)\cap B|\le\alpha(H\ind{B})$. Moreover, $t(\mathcal Q)\subseteq t(\mathcal P)$, so $|\mathcal Q|\le|\mathcal P|$. By construction, (3) holds. The dual follows by reversing all arcs.
\end{proof}

\begin{proof}[Proof of Theorem~\ref{thm:hamilton-packing}]
Fix $a,t$. Let $h,C$ be as in \eqref{eq:localbudget} and set
\begin{align}
q&=(40a+3)(2t-1)a+1,\qquad m=60(q+t),\label{hc:eq:packingp}\\
k&=t\bigl(2mh+a(2h+2t+3)+m+1\bigr),\label{hc:eq:k0}\\
L&=(12tmh-3)a(2a+1)+3tmh+2(10a+2)k.\label{eq:packing-L}
\end{align}
Set
\begin{equation}\label{hc:eq:packingbound}
F(a,t)=\max\{K(a,k)+L,\ 8(L+C+10a+t+2)\}.
\end{equation}
{Write $b=\ln(a+1)$. Using $c\le18ab$ as above, we obtain $h\le450a^3b$, $C\le10^5a^6b^2$ and, by \eqref{hc:eq:packingp}--\eqref{eq:packing-L}, $m\le5280a^2t$, $k\le5\cdot10^6a^5bt^2$ and $L\le3\cdot10^8a^7bt^2$. Hence $K(a,k)\le10^{15}a^{10}b^3t^2$ and, by \eqref{hc:eq:packingbound} and $b\ge\ln 2$, $F(a,t)\le10^{16}a^{10}b^3t^2$.}
Suppose $\alpha(D)\le a$ and $\kappa(D)\ge F(a,t)$.

\textbf{Step 1. Choose the structures and reserve the insert arcs.} For each $v\in V(D)$, let $A_v^{\rm ins}:=\{xy\in A(D):xv,vy\in A(D)\}$ be the set of \textbf{insert arcs} for $v$. Let $E:=\{v\in V(D):A_v^{\rm ins}\text{ contains no }3tmh\text{ pairwise vertex-disjoint arcs}\}$. We first prove that
\begin{equation}\label{hc:lem:bad}
|E|\le(12tmh-3)a(2a+1).
\end{equation}

For each $v\in E$, let $F_v$ be the set of end-vertices of a maximal family of pairwise vertex-disjoint arcs in $A_v^{\rm ins}$. Then $|F_v|\le6tmh-2$ and every arc in $A_v^{\rm ins}$ has an end-vertex in $F_v$. Define a graph $H_E$ by $V(H_E)=E$ and $E(H_E)=\{uv:u,v\in E,\ u\ne v,\ u\in F_v\text{ or }v\in F_u\}$. For every nonempty $W\subseteq E$, we have $|E(H_E[W])|\le\sum_{v\in W}|F_v\cap W|\le(6tmh-2)|W|$. By Lemma~\ref{lem:colour}, $\chi(H_E)\le12tmh-3$. For any colour class $B$ of a proper $(12tmh-3)$-colouring of $H_E$, there are no distinct $u,v,w\in B$ with $uv,vw,uw\in A(D)$, since otherwise $uw\in A_v^{\rm ins}$ and $\{u,w\}\cap F_v=\emptyset$. Thus $N_{D\ind{B}}^+(v)$ and $N_{D\ind{B}}^-(v)$ are independent for every $v\in B$. Hence $\Delta(UG(D\ind{B}))\le2a$ and, by Lemma~\ref{lem:colour}, $|B|\le(2a+1)\alpha(D\ind{B})\le a(2a+1)$. Summing over the colour classes gives \eqref{hc:lem:bad}.

For $(i,j)\in[t]\times[m]$ in lexicographic order, set $W_{i,j}:=E\cup\bigcup_{(r,b)<(i,j)}Z_{r,b}$ and $D_{i,j}:=D-W_{i,j}$. Since $|W_{i,j}|\le|E|+(tm-1)h<L$ by \eqref{hc:lem:bad} and \eqref{eq:packing-L}, we have $\alpha(D_{i,j})\le a$ and $\kappa(D_{i,j})\ge\kappa(D)-L\ge C$ by \eqref{hc:eq:packingbound}. Apply Lemma~\ref{hc:lem:system} in $D_{i,j}$ and denote the resulting objects by $Z_{i,j},M_{i,j},\pi_{i,j},\mathcal R_{i,j},T_{i,j},S_{i,j},O_{i,j},I_{i,j}$.

Set ${Z_i}:=\bigcup_{j\in[m]}Z_{i,j}$ and ${Z}:=\bigcup_{i\in[t]}Z_i$. By construction, the sets $Z_{i,j}$ are pairwise disjoint, $Z\cap E=\emptyset$ and $|Z_i|\le mh$ for every $i\in[t]$.
{Choose the arcs $x_vy_v$, $v\in Z$, successively. Before choosing $x_vy_v$, let $W_v$ be the union of $Z$ and the ends of all previously chosen arcs.} Since $v\notin E$ and $|W_v|\le3|Z|-2<3tmh$, we may choose an arc $x_vy_v\in A_v^{\rm ins}\cap A(D-W_v)$. Set ${U_i}:=\bigcup_{v\in Z_i}\{x_v,y_v\}$ for every $i\in[t]$ and ${J}:=E\cup Z\cup\bigcup_{i\in[t]}U_i$. By \eqref{hc:lem:bad} and \eqref{eq:packing-L},
\begin{equation}\label{hc:eq:protect}
|J|\le(12tmh-3)a(2a+1)+3tmh=L-2(10a+2)k.
\end{equation}
For each $i\in[t]$, reserve the arc set $F_i^0:=\bigcup_{j\in[m]}\bigcup_{R\in\mathcal R_{i,j}}A(R)\cup\bigcup_{v\in Z_i}\{x_vy_v,x_vv,vy_v\}$. By construction, $F_i^0\subseteq A(D\ind{J})$ and $F_i^0\cap F_r^0=\emptyset$ for distinct $i,r\in[t]$.

\textbf{Step 2. Link all prescribed pairs simultaneously.} We construct paths $P_1,\ldots,P_t$ such that $J\setminus Z_i\subseteq V(P_i)$ for every $i\in[t]$ and the arc sets $A(P_i)\cup F_i^0$, $i\in[t]$, are pairwise disjoint. For each $i\in[t]$ in turn, if $J\setminus(Z_i\cup U_i)=\emptyset$, set $\mathcal L_i:=\emptyset$. Otherwise, let
\[
H_i:=\left(D-\left(\bigcup_{r\in[t]}F_r^0
\cup\bigcup_{r<i}\bigcup_{P\in\mathcal L_r}A(P)\right)\right)
\ind{J\setminus(Z_i\cup U_i)}.
\]
The deleted short paths, insert reservations and earlier path-factors lower each in- and out-degree in $D\ind{J\setminus(Z_i\cup U_i)}$ by at most $h$, $2$ and $i-1$, respectively. By Lemma~\ref{hc:lem:loss}, $\alpha(H_i)\le a(2h+2t+3)$. By Theorem~\ref{hc:thm:GM}, choose a path-factor $\mathcal L_i$ of $H_i$ with $|\mathcal L_i|\le a(2h+2t+3)$. Set $\mathcal P_i^0:=\mathcal L_i\cup\{x_vy_v:v\in Z_i\}$, where each arc denotes a one-arc path. Thus $\mathcal P_i^0$ is a path-factor of $D\ind{J\setminus Z_i}$, and
\begin{equation}\label{eq:piececount}
\ell_i:=|\mathcal P_i^0|\le mh+a(2h+2t+3).
\end{equation}

For each $i\in[t]$, define the sets of \textbf{good initial vertices} and \textbf{good terminal vertices}, respectively, by
\[
\begin{aligned}
G_i^-&:=\{u\in V(D)\setminus J:
|\{j\in[m]:N_D^-(u)\cap O_{i,j}\ne\emptyset\}|>4m/5\},\\
G_i^+&:=\{u\in V(D)\setminus J:
|\{j\in[m]:N_D^+(u)\cap I_{i,j}\ne\emptyset\}|>4m/5\}.
\end{aligned}
\]
For $\varepsilon\in\{-,+\}$, a vertex $u\in V(D)\setminus J$ is \textbf{bad} in direction $\varepsilon$ for $i$ if $u\notin G_i^\varepsilon$. By Lemma~\ref{hc:lem:near}(i)--(ii) and its dual, for every $u\in V(D)\setminus(J\cup G_i^\varepsilon)$,
$|\{j\in[m]:\exists b\in[a],\ u\in E_{j,b}^\varepsilon,\ \lambda_{j,b}^\varepsilon\le d_D^\varepsilon(u)\}|\ge m/5$.

For each $i\in[t]$, set $\mathcal P_i^1:=\mathcal P_i^0\cup\bigcup_{j\in[m]}(\{R_{ee}:e\in M_{i,j}\setminus\{0\}\}\cup\{s_0,t_0\})$, where $s_0,t_0$ denote the one-vertex paths of $Z_{i,j}$. By Lemma~\ref{hc:lem:system}, $\mathcal P_i^1$ consists of $\ell_i+m+\sum_{j\in[m]}|M_{i,j}|$ pairwise vertex-disjoint paths. For each $i\in[t]$ and each $(u,v)$-path $P\in\mathcal P_i^1$, we choose a \textbf{backward extension} $P_{i,u}^-$ from $u_i^{-*}\in G_i^-$ to $u$ and a \textbf{forward extension} $P_{i,v}^+$ from $v$ to $v_i^{+*}\in G_i^+$, both of length at most $10a+1$. Set $\widehat P:=P_{i,u}^-\circ P\circ P_{i,v}^+$.
By \eqref{eq:piececount}, \eqref{hc:eq:k0} and $\sum_{j\in[m]}|M_{i,j}|\le mh$, we have $\sum_{i\in[t]}|\mathcal P_i^1|\le k-t$. Hence the extensions and the vertices $x_i,y_i$, $i\in[t]$, require at most
\begin{equation}\label{hc:eq:paircount}
2(10a+1)\sum_{i\in[t]}|\mathcal P_i^1|+2t
\le2(10a+1)(k-t)+2t
\le2(10a+2)k
\end{equation}
new vertices. For $i=1,\ldots,t$ in turn, choose $P_{i,u}^-$ and $P_{i,v}^+$ successively for each $(u,v)$-path in $\mathcal P_i^1$. Before choosing each extension, set $W:=J\cup\bigcup_R V(R)$, where $R$ ranges over all previously chosen extensions. By \eqref{hc:eq:protect}, \eqref{hc:eq:paircount} and \eqref{hc:eq:packingbound},
$\delta^0(D)\ge\kappa(D)>2(L+10a+1)\ge2(|W|+10a+1)$.

Fix $i\in[t]$ and an $(u,v)$-path $P\in\mathcal P_i^1$. Since $\delta^0(D)>2(|W|+10a+1)$, choose $w\in N_D^+(v)\setminus W$. For each $j\in[m]$, $I_{i,j}$ is an almost in-dominating set in $D-(W_{i,j}\cup O_{i,j})$ and $W_{i,j}\cup O_{i,j}\cup I_{i,j}\subseteq J\subseteq W$. Hence, by Lemma~\ref{lem:joint}(ii) with $\ell=10$, there exists a $(w,{v_i^{+*}})$-path $R$ in $D-W$ of length at most $10a$ with ${v_i^{+*}}\in G_i^+$. Set ${P_{i,v}^+}:=vw\circ R$. Then ${P_{i,v}^+}$ has length at most $10a+1$ and $V({P_{i,v}^+})\cap W=\{v\}$. Update $W:=W\cup V({P_{i,v}^+})$. Since $O_{i,j}$ is an almost out-dominating set in $D-W_{i,j}$ and $W_{i,j}\cup O_{i,j}\subseteq W$ for every $j\in[m]$, by the dual of Lemma~\ref{lem:joint}(ii), we similarly obtain a $({u_i^{-*}},u)$-path ${P_{i,u}^-}$ of length at most $10a+1$ with ${u_i^{-*}}\in G_i^-$ and $V({P_{i,u}^-})\cap W=\{u\}$.

Set $\widehat{\mathcal P}_i:=\{\widehat P:P\in\mathcal P_i^1\}$ and $B_i:=\bigcup_{P\in\widehat{\mathcal P}_i}V(P)$ for each $i\in[t]$. Every vertex of $B_i\cap J$ is internal to a path in $\widehat{\mathcal P}_i$. By \eqref{hc:eq:packingbound}, \eqref{hc:eq:protect} and \eqref{hc:eq:paircount}, choose distinct vertices $x_i,y_i$, $i\in[t]$, outside $J\cup\bigcup_{r\in[t]}B_r$. Set $G_i:=(B_i\setminus J)\cup\{x_i,y_i\}$ and $G:=\bigcup_{i\in[t]}G_i$. Then the $G_i$ are pairwise disjoint and $|J\cup G|\le L$.

For each $(i,j)\in[t]\times[m]$, let $(t_{i,j,0},s_{i,j,0})$ be the special pair in $M_{i,j}$ and set $b_{i,j}:=(s_{i,j,0})_i^{-*}$ and $d_{i,j}:=(t_{i,j,0})_i^{+*}$. For each $i\in[t]$, arrange the $\ell_i$ paths $\widehat P$, $P\in\mathcal P_i^0$, and the $m$ structures $Z_{i,1},\ldots,Z_{i,m}$ in an arbitrary order. For each $r\in[\ell_i+m]$, let $b'_{i,r}$ and $d'_{i,r}$ be the initial and terminal vertices of $\widehat P$ if the $r$th object is $\widehat P$, and let $(b'_{i,r},d'_{i,r}):=(b_{i,j},d_{i,j})$ if it is $Z_{i,j}$. Set $d'_{i,0}:=x_i$ and $b'_{i,\ell_i+m+1}:=y_i$. For each $i\in[t]$, define
\[
\mathcal M_i:=
\bigcup_{j\in[m]}
\{((s_e)_i^{+*},(t_{\pi_{i,j}(e)})_i^{-*}):e\in M_{i,j}\}
\cup
\{(d'_{i,r},b'_{i,r+1}):0\le r\le\ell_i+m\}.
\]
By construction, each extension end occurs in exactly one pair and all prescribed ends are distinct. By \eqref{eq:piececount} and \eqref{hc:eq:k0},
\[
\sum_{i\in[t]}|\mathcal M_i|
=\sum_{i\in[t]}\left(\sum_{j\in[m]}|M_{i,j}|+\ell_i+m+1\right)
\le k.
\]

Set $X:=\bigcup_{i\in[t]}\bigcup_{(u,v)\in\mathcal M_i}\{u,v\}$ and $D':=D-(J\cup(G\setminus X))$. Since $|J\cup G|\le L$, by \eqref{hc:eq:packingbound}, $\alpha(D')\le a$ and $\kappa(D')\ge\kappa(D)-L\ge K(a,k)$. By Theorem~\ref{thm:linked} {(adding arbitrary disjoint pairs of unused vertices if fewer than $k$ pairs are prescribed)}, choose pairwise vertex-disjoint $(u,v)$-paths $L_{uv}$ in $D'$ for all $(u,v)\in\bigcup_{i\in[t]}\mathcal M_i$. By the definition of $D'$ and the disjointness of the paths, $V(L_{uv})\cap(J\cup G)=\{u,v\}$ for every $(u,v)\in\bigcup_{i\in[t]}\mathcal M_i$.
See Figure~\ref{fig:packing-construction} for the constructions in Steps~1 and~2.
\begin{figure}[htbp]
\centering
\begin{tikzpicture}[
    x=1cm,y=1cm,
    >=Stealth,
    font=\small,
    pt/.style={circle,fill=black,inner sep=1.3pt},
    short/.style={->,blue!75!black,line width=.55pt},
    ext/.style={->,red!85!black,line width=.55pt},
    conn/.style={->,green!50!black,line width=.55pt},
    bound/.style={draw=gray,dashed,rounded corners=3pt,line width=.4pt},
    every node/.style={text=black},
    every label/.style={font=\small,inner sep=1.4pt}
]

\begin{scope}

\node at (0,3.68) {$(a)$};

\draw[bound] (-1.29,-.55) rectangle (1.29,2.24);
\node at (0,.48) {$Z_{i,j}$};

\node[pt,label={below right:$s_{i,j,0}$}]
    (s0) at (-1.12,2.13) {};
\node[pt,label={below left:$t_e$}]
    (te) at (1.12,2.13) {};
\node[pt,label={left:$s_e$}]
    (se) at (1.12,.83) {};
\node[pt,label={above left:$t_f$}]
    (tf) at (1.12,-.44) {};
\node[pt,label={above right:$s_f$}]
    (sf) at (-1.12,-.44) {};
\node[pt,label={right:$t_{i,j,0}$}]
    (t0) at (-1.12,.83) {};

\draw[short] (te)--
    node[left,near end] {$R_{ee}$} (se);
\draw[short] (tf)--
    node[above] {$R_{ff}$} (sf);

\draw[ext,dashed,opacity=.75] (t0)--
    node[right,midway,font=\scriptsize]
    {$R_{e^0_{i,j}e^0_{i,j}}$} (s0);

\draw[red!85!black,line width=.6pt]
    (-1.20,1.42)--(-1.04,1.58)
    (-1.04,1.42)--(-1.20,1.58);

\draw[conn] (s0) to[out=65,in=115,looseness=.85]
    node[above] {$Q_{e^0_{i,j}}$} (te);
\draw[conn] (se) to[out=0,in=0,looseness=1.7]
    node[right] {$Q_e$} (tf);
\draw[conn] (sf) to[out=180,in=220,looseness=1.7]
    node[left] {$Q_f$} (t0);

\node[pt,label={above:$b_{i,j}$}]
    (b) at (-1.92,2.63) {};
\node[pt,label={left:$d_{i,j}$}]
    (d) at (-1.93,1.38) {};

\draw[ext] (b)--(s0);
\draw[ext] (t0)--(d);

\node at (0,-.94)
    {$\pi_{i,j}=(e^0_{i,j}\ e\ f)$};

\node[pt,label={above:$v$}]
    (v) at (0,-1.48) {};
\node[pt,label={below:$x_v$}]
    (xv) at (-.98,-2.25) {};
\node[pt,label={below:$y_v$}]
    (yv) at (.98,-2.25) {};

\draw[short] (xv)--(yv);
\draw[ext] (xv)--(v)--(yv);

\node at (0,-2.88) {Reserved insert arc};

\end{scope}

\begin{scope}[xshift=5.15cm]

\node at (0,3.68) {$(b)$};

\draw[bound] (-1.8,1.71) rectangle (1.8,2.72);
\node at (0,2.48) {$J$};

\node[pt,label={above:$s_e$}]
    (s) at (-1.25,1.94) {};
\node[pt,label={above:$t_{\pi_{i,j}(e)}$}]
    (t) at (1.25,1.94) {};
\node[pt,label={below left:$(s_e)_i^{+*}$}]
    (sp) at (-1.25,.5) {};
\node[pt,label={below right:$(t_{\pi_{i,j}(e)})_i^{-*}$}]
    (tm) at (1.25,.5) {};

\draw[ext] (s)--
    node[left] {$P^+_{i,s_e}$} (sp);
\draw[ext] (tm)--
    node[right] {$P^-_{i,t_{\pi_{i,j}(e)}}$} (t);
\draw[conn] (sp)--
    node[above] {$L$} (tm);

\node at (0,-.45) {$Q_e$};

\draw[bound] (-.82,-1.33) rectangle (.82,-2.53);
\node at (0,-1.53) {$J$};

\node[pt,label={above:$u_i^{-*}$}]
    (um) at (-1.79,-2.08) {};
\node[pt,label={below:$u$}]
    (u) at (-.58,-2.08) {};
\node[pt,label={below:$v$}]
    (vv) at (.58,-2.08) {};
\node[pt,label={above:$v_i^{+*}$}]
    (vp) at (1.79,-2.08) {};

\draw[ext] (um)--
    node[below] {$P^-_{i,u}$} (u);
\draw[short] (u)--
    node[above] {$P$} (vv);
\draw[ext] (vv)--
    node[below] {$P^+_{i,v}$} (vp);

\node at (0,-2.88) {$\widehat P$};

\end{scope}

\begin{scope}[xshift=10.6cm]

\node at (0,3.68) {$(c)$};

\node[pt,label={left:$x_i=d'_{i,0}$}]
    (x) at (0,2.75) {};

\node[pt,label={left:$b'_{i,1}$}]
    (b1) at (0,1.93) {};
\node[pt,label={left:$d'_{i,1}$}]
    (d1) at (0,1.19) {};

\draw[bound] (-.10,2.09) rectangle (1.08,1.02);
\draw[short] (b1)--
    node[right] {$\widehat P$} (d1);
\draw[conn] (x)--
    node[right] {$L_{d'_{i,0}b'_{i,1}}$} (b1);

\node[pt,label={left:$b'_{i,r}=b_{i,j}$}]
    (br) at (0,.39) {};
\node[pt,label={left:$d'_{i,r}=d_{i,j}$}]
    (dr) at (0,-.35) {};

\draw[bound] (-.10,.55) rectangle (1.08,-.52);
\draw[short] (br)--
    node[right] {$H_{i,j}$} (dr);
\draw[conn,dashed] (d1)--
    node[right] {$\cdots$} (br);

\node[pt,label={left:$b'_{i,r+1}$}]
    (bn) at (0,-1.18) {};
\node[pt,label={left:$d'_{i,r+1}$}]
    (dn) at (0,-1.92) {};

\draw[bound] (-.10,-1.02) rectangle (1.08,-2.09);
\draw[short] (bn)--
    node[right] {$H'_{i,r+1}$} (dn);
\draw[conn] (dr)--
    node[right] {$L_{d'_{i,r}b'_{i,r+1}}$} (bn);

\node[pt,label={left:$y_i=b'_{i,\ell_i+m+1}$}]
    (y) at (0,-2.65) {};

\draw[conn,dashed] (dn)--
    node[right] {$\cdots$} (y);

\node at (.7,-2.88) {$P_i$};

\end{scope}
\end{tikzpicture}
\caption{The constructions in Steps~1 and~2:
(a) a linkage structure and an insert arc;
(b) the constructions of $Q_e$ and $\widehat P$;
(c) the concatenation of the paths $H'_{i,r}$
and $L_{d'_{i,r}b'_{i,r+1}}$ into $P_i$.}
\label{fig:packing-construction}
\end{figure}
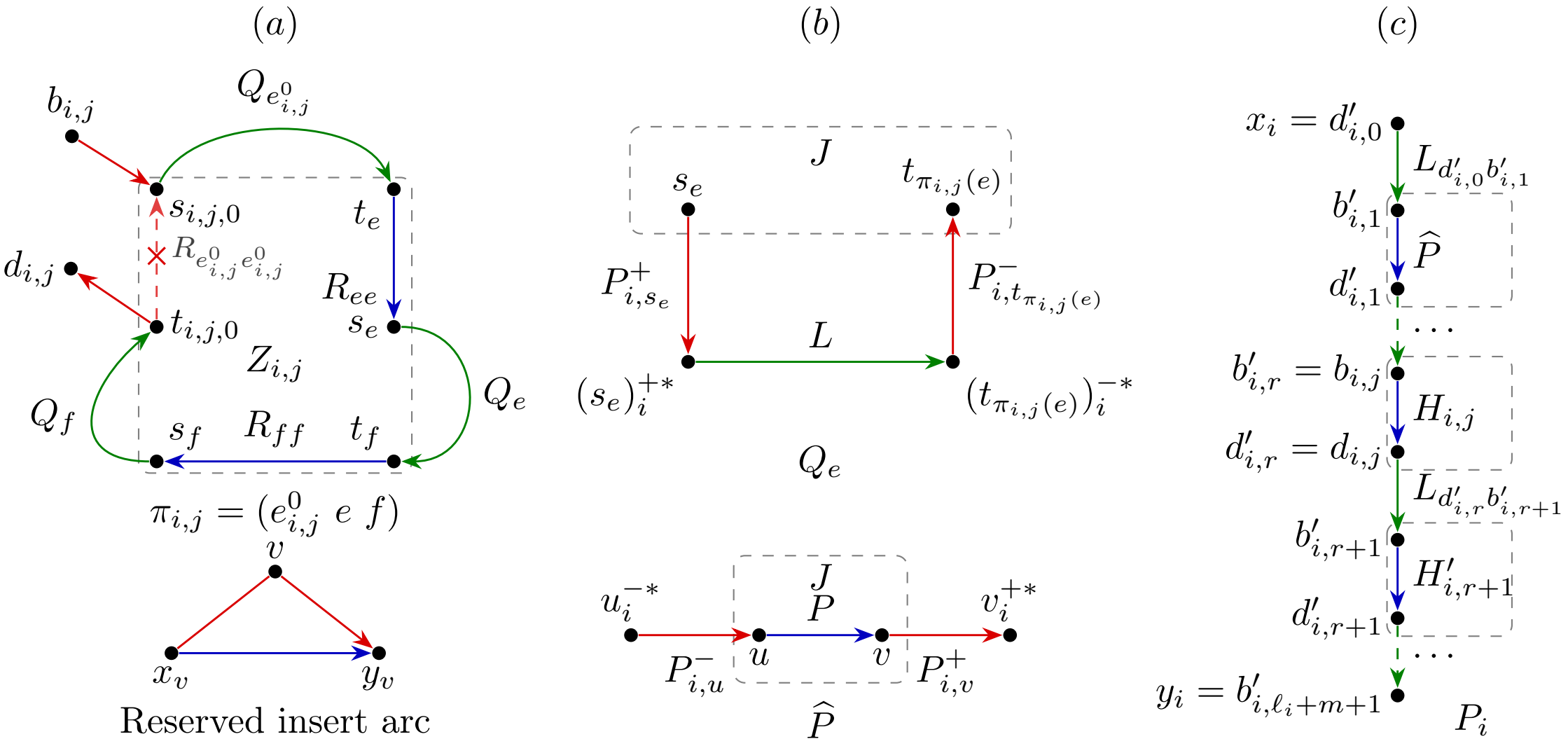

For each $(i,j)\in[t]\times[m]$ and $e\in M_{i,j}$, set
\[
Q_e:=P^+_{i,s_e}\circ
L_{(s_e)_i^{+*}(t_{\pi_{i,j}(e)})_i^{-*}}
\circ P^-_{i,t_{\pi_{i,j}(e)}}.
\]
By construction, the paths $Q_e$ are pairwise vertex-disjoint and $V(Q_e)\cap J=\{s_e,t_{\pi_{i,j}(e)}\}$ for every $e\in M_{i,j}$. Let $e^0_{i,j}:=(t_{i,j,0},s_{i,j,0})$ be the special pair in $M_{i,j}$. By Lemma~\ref{hc:lem:system}(3), $H^0_{i,j}:=\bigcup_{e\in M_{i,j}}Q_e\cup\bigcup_{e\in M_{i,j}\setminus\{e^0_{i,j}\}}R_{ee}$ is an $(s_{i,j,0},t_{i,j,0})$-path. Set $H_{i,j}:=P^-_{i,s_{i,j,0}}\circ H^0_{i,j}\circ P^+_{i,t_{i,j,0}}$, a $(b_{i,j},d_{i,j})$-path. For each $i\in[t]$ and $r\in[\ell_i+m]$, let $H'_{i,r}$ be the unique $(b'_{i,r},d'_{i,r})$-path in $\{\widehat P:P\in\mathcal P_i^0\}\cup\{H_{i,j}:j\in[m]\}$. By the disjointness of the extended paths and connecting paths,
\[
P_i:=\bigcup_{r\in[\ell_i+m]}H'_{i,r}
\cup\bigcup_{r=0}^{\ell_i+m}L_{d'_{i,r}b'_{i,r+1}}
\]
is an $(x_i,y_i)$-path containing $J\setminus Z_i$. For every $j\in[m]$,
\begin{equation}\label{eq:initial-structure-coverage}
V(P_i)\cap Z_{i,j}=\{s_{i,j,0},t_{i,j,0}\}
\cup\bigcup_{e\in M_{i,j}\setminus\{e^0_{i,j}\}}V(R_{ee}).
\end{equation}

Set $F_i:=A(P_i)\cup F_i^0$ for each $i\in[t]$. By Steps~1 and~2, $A(P_i)\cap A(D\ind{J})\subseteq F_i^0\cup\bigcup_{P\in\mathcal L_i}A(P)$. Hence
\begin{equation}\label{eq:reservation-invariants}
\begin{aligned}
J\setminus Z_i\subseteq V(P_i)\ (\text{for each }i\in[t]),\qquad F_i\cap F_j=\emptyset,\ V(P_i)\cap V(P_j)\subseteq J\ (\text{for each }1\le i<j\le t).
\end{aligned}
\end{equation}
Since $F_i^0\subseteq A(D\ind{J})$ for every $i\in[t]$, at most one arc of $\bigcup_{i\in[t]}F_i$ enters and at most one leaves each vertex outside $J$.

\textbf{Step 3. Repair the ends of the paths.} For $i=1,\ldots,t$ in turn, suppose that we have chosen pairwise arc-disjoint Hamilton cycles $C_1,\ldots,C_{i-1}$ such that $\bigl(\bigcup_{r<i}A(C_r)\bigr)\cap\bigl(\bigcup_{r\ge i}F_r\bigr)=\emptyset$. Set
\begin{equation}\label{hc:eq:residual}
{D_i}:=D-\left(\bigcup_{r<i}A(C_r)\cup\bigcup_{r>i}F_r\right).
\end{equation}
By the induction hypothesis and \eqref{eq:reservation-invariants}, $F_i\subseteq A(D_i)$. By \eqref{eq:reservation-invariants} and $F_r^0\subseteq A(D\ind{J})$ for every $r\in[t]$,
\begin{equation}\label{hc:eq:loss}
d_{D_i}^\pm(v)\ge d_D^\pm(v)-\min\{i,t-1\}
\ge d_D^\pm(v)-(t-1), \text{ for every $v\in V(D)\setminus J$.}
\end{equation}

Set $X_i:=V(D)\setminus(V(P_i)\cup Z_i)$. By \eqref{eq:reservation-invariants}, $X_i\cap J=\emptyset$. If $X_i\ne\emptyset$, then $\alpha(D_i\ind{X_i})\le(2t-1)a$ by \eqref{hc:eq:loss} and Lemma~\ref{hc:lem:loss}, so by Theorem~\ref{hc:thm:GM}, choose a path-factor $\mathcal Q_i$ of $D_i\ind{X_i}$ with $|\mathcal Q_i|\le(2t-1)a$; otherwise set $\mathcal Q_i:=\emptyset$. Set $\calP:=\mathcal Q_i\cup\{P_i\}$, where $V(\calP):=\bigcup_{P\in\calP}V(P)$. Then $|\calP|\le(2t-1)a+1$, $V(D)\setminus V(\calP)=Z_i\setminus V(P_i)$, and all ends of $\calP$ lie outside $J$. Set $B_0:=B_i$. By construction, every vertex of $J\cap V(\calP)$ is internal to a path in $\widehat{\mathcal P}_i$, and $|J\cup B_0|\le L$ by \eqref{hc:eq:protect} and \eqref{hc:eq:paircount}.

To ensure that every initial vertex belongs to $G_i^-$ and every terminal vertex belongs to $G_i^+$, we modify $\calP$ by preserving all paths in $\widehat{\mathcal P}_i$ while allowing the deletion of arcs of the connecting paths.

\begin{claim}\label{hc:lem:repair}
There exist a path-factor $\mathcal P^*$ of $D_i\ind{V(\calP)}$ and a set $J_i^*\subseteq[m]$ with $|\mathcal P^*|\le q$ and $|J_i^*|\le4q$ such that every initial vertex of $\mathcal P^*$ belongs to $G_i^-$, every terminal vertex belongs to $G_i^+$, and every path in $\widehat{\mathcal P}_i\cup\{H_{i,j}:j\in[m]\setminus J_i^*\}$ is a subpath of a path in $\mathcal P^*$.
\end{claim}

\begin{proof}
Set $J_i^*:=\emptyset$. {Throughout, preserve $V(\calP)$ and every path in $\widehat{\mathcal P}_i$, and maintain that each $H_{i,j}$ with $j\notin J_i^*$ is a subpath of a path in $\calP$.} Let $(E_\nu,\lambda_\nu)$, $\nu\in[2am]$, be the exceptional pairs associated with the $2m$ sets $O_{i,j},I_{i,j}$, $j\in[m]$, counted with multiplicity.
For $\varepsilon\in\{-,+\}$ and $v\in V(D)\setminus(J\cup G_i^\varepsilon)$, define
\begin{equation}\label{hc:eq:rank}
{r^\varepsilon(v)}:=
\left\lfloor\frac{10}{m}
|\{\nu\in[2am]:\lambda_\nu\le d_D^\varepsilon(v)\}|
\right\rfloor.
\end{equation}
By Step~2, $m/5\le|\{\nu\in[2am]:\lambda_\nu\le d_D^\varepsilon(v)\}|\le2am$, and hence $2\le r^\varepsilon(v)\le20a$. For a bad end $v$ in direction $\varepsilon$, set $d:=d_D^\varepsilon(v)$ and
\[
U_v^\varepsilon:=
\{u\in V(D):|\{\nu\in[2am]:u\in E_\nu,\ \lambda_\nu\le d\}|\ge m/10\}.
\]
By Step~2, $v\in U_v^\varepsilon$. By Lemma~\ref{hc:lem:near}(iii),
\begin{equation}\label{hc:eq:lowthreshold}
|U_v^\varepsilon|
\le\frac{10}{m}\sum_{\nu\in[2am]:\lambda_\nu\le d}|E_\nu|
\le d/5.
\end{equation}

Set $H:=\bigcup_{P\in\calP}P$ and $W_v:=J\cup B_0\cup U_v^\varepsilon$. For each $w\in V(H)$, let $N_H[w]:=\{w\}\cup N_H^-(w)\cup N_H^+(w)$. Since $|N_H[w]|\le3$,
\[
\left|W_v\cup\bigcup_{z\in W_v\cap V(H)}N_H[z]\right|
\le3|W_v|.
\]
By \eqref{hc:eq:packingbound} and \eqref{hc:eq:lowthreshold}, $3|W_v|+t-1\le3L+3d/5+t-1\le39d/40<d$. Since $V(D)\setminus V(H)\subseteq J\subseteq W_v$ and $d_{D_i}^\varepsilon(v)\ge d-(t-1)$ by \eqref{hc:eq:loss}, choose $w\in N_{D_i}^\varepsilon(v)\setminus W_v$ with $N_H[w]\cap W_v=\emptyset$.

Set $J_i^*:=J_i^*\cup\{j\in[m]:V(H_{i,j})\cap(\{v\}\cup N_H[w])\ne\emptyset\}$. Let $A_w:=\{xy\in A(H):w\in\{x,y\}\}$ and let $e_v:=vw$ if $\varepsilon=+$ and $e_v:=wv$ otherwise. Set $H':=(V(H),(A(H)\setminus A_w)\cup\{e_v\})$. Since $v\in W_v$ and $N_H[w]\cap W_v=\emptyset$, no arc in $A_w$ is incident with $v$. Thus $w$ is isolated in $H-A_w$, and $v$ remains a terminal vertex if $\varepsilon=+$ and an initial vertex if $\varepsilon=-$.  Hence the components of $H'$ form a path-factor $\calP'$ of $D_i\ind{V(\calP)}$ with $|\calP'|=|\calP|+|A_w|-1\le|\calP|+1$. Every new end belongs to $N_H[w]\subseteq V(H)\setminus W_v$. Since $N_H[w]\cap B_0=\emptyset$, $A_w\cap\bigcup_{P\in\widehat{\mathcal P}_i}A(P)=\emptyset$. Replace $\calP$ by $\calP'$. {By the update of $J_i^*$, every $H_{i,j}$ with $j\notin J_i^*$ is still a subpath of a path in $\calP$.}

Suppose that a new end $u$ is bad in direction $\eta\in\{-,+\}$. By Step~2 and $u\notin U_v^\varepsilon$, at least $m/5$ indices $\nu$ satisfy $u\in E_\nu$ and $\lambda_\nu\le d_D^\eta(u)$, of which fewer than $m/10$ satisfy $\lambda_\nu\le d$. Hence $|\{\nu\in[2am]:d<\lambda_\nu\le d_D^\eta(u)\}|>m/10$ and, by \eqref{hc:eq:rank},
\begin{equation}\label{eq:rankrise}
r^\eta(u)\ge r^\varepsilon(v)+1.
\end{equation}
For $r=2,\ldots,20a$ in turn, suppose that every bad end has rank at least $r$. For each $\varepsilon\in\{-,+\}$, set
\[
B_r^\varepsilon:=
\{v\in V(\calP)\setminus(J\cup B_0\cup G_i^\varepsilon):
r^\varepsilon(v)\le r\}.
\]
By \eqref{hc:eq:loss} and Lemma~\ref{hc:lem:loss}, $\alpha(D_i\ind{B_r^\varepsilon})\le(2t-1)a$ whenever $B_r^\varepsilon\ne\emptyset$.

Apply Lemma~\ref{lem:compress} to $B_r^-$ and then its dual to $B_r^+$, omitting empty sets and updating $\calP$ after each application. Since $B_r^\varepsilon\cap(J\cup B_0)=\emptyset$, every path in $\widehat{\mathcal P}_i$ is preserved. {The first compression creates no new terminal vertices and the second creates no new initial vertices.} Every new end $u$ in direction $\varepsilon$ satisfies $u\notin J\cup B_r^\varepsilon$ and $u\in B_0$ only if $u\in G_i^\varepsilon$. Hence $u\in G_i^\varepsilon$ or $r^\varepsilon(u)>r$. {Indeed, every vertex of $B_0$ is on a preserved extended path, whose ends are good. For each $j\notin J_i^*$, the subpath $H_{i,j}$ has both ends in $B_0$, so neither the initial nor the terminal compression can reach an arc of $H_{i,j}$.} After both compressions, set $H:=\bigcup_{P\in\calP}P$. By Lemma~\ref{lem:compress} and its dual,
\[
\sum_{\varepsilon\in\{-,+\}}
|\{v\in B_r^\varepsilon:d_H^\varepsilon(v)=0\}|
\le2(2t-1)a.
\]
By \eqref{eq:rankrise}, at most $2(2t-1)a$ repairs eliminate all bad ends of rank $r$ without creating bad ends of rank at most $r$. Since neither compression increases $|\calP|$ and each repair increases $|\calP|$ by at most one, after processing all $r\in\{2,\ldots,20a\}$, the resulting path-factor $\mathcal P^*:=\calP$ satisfies
\[
|\mathcal P^*|\le(2t-1)a+1+2(20a-1)(2t-1)a\le q
\]
by \eqref{hc:eq:packingp}.

Since the paths $H_{i,j}$, $j\in[m]$, are pairwise vertex-disjoint, each repair adds at most
\[
|\{j\in[m]:V(H_{i,j})\cap(\{v\}\cup N_H[w])\ne\emptyset\}|
\le|\{v\}\cup N_H[w]|\le4
\]
indices to $J_i^*$. Hence $|J_i^*|\le4\cdot2(20a-1)(2t-1)a<4q$. By construction and Lemma~\ref{lem:compress}, for each $j\in[m]\setminus J_i^*$, there exists $P\in\mathcal P^*$ such that $H_{i,j}\subseteq P$.
\end{proof}

\textbf{Step 4. Join the paths and close the cycle.}
By Claim~\ref{hc:lem:repair}, set $\calP:=\mathcal P^*$. Every $(s,v)$-path $P\in\calP$ satisfies $s\in G_i^-$ and $v\in G_i^+$. Moreover, $V(D)\setminus Z_i\subseteq V(\calP)$ and $\{x_vy_v:v\in Z_i\}\subseteq A(\calP)$. We preserve these properties at every join.

Set $J_i':=J_i^*$. By \eqref{eq:initial-structure-coverage} and Claim~\ref{hc:lem:repair}, for each $j\in[m]\setminus J_i'$, there exists a unique $H\in\calP$ such that $H_{i,j}\subseteq H$ and $V(\calP)\cap Z_{i,j}=V(H_{i,j})\cap Z_{i,j}$. We also preserve these properties at every join for all $j\in[m]\setminus J_i'$. For any initial vertex $s$ and terminal vertex $v$ of $\calP$, set $J(s,v):=\{j\in[m]:N_{D_i}^+(v)\cap I_{i,j}\ne\emptyset,\ N_{D_i}^-(s)\cap O_{i,j}\ne\emptyset\}$. Since $s\in G_i^-$, $v\in G_i^+$ and the sets $O_{i,j}$ (respectively, $I_{i,j}$) are pairwise disjoint, by \eqref{hc:eq:loss},
\begin{equation}\label{hc:eq:goodblocks}
|J(s,v)|>2(4m/5-(t-1))-m=3m/5-2(t-1).
\end{equation}
Since $|J_i^*|\le4q$ and each join below decreases $|\calP|$ by one and increases $|J_i'|$ by one, throughout the process we have $|J_i'|\le4q+|\mathcal P^*|-|\calP|\le5q-1$. By \eqref{hc:eq:packingp},
\begin{equation}\label{hc:eq:goodcount}
3m/5-2(t-1)>(m+5q)/2.
\end{equation}

For each $P\in\calP$, set $J(P):=\{j\in[m]\setminus J_i':H_{i,j}\subseteq P\}$. If $|\calP|\ge2$, choose an $(s,v)$-path $P\in\calP$ minimizing $|J(P)|$. Since $\sum_{H\in\calP}|J(H)|=m-|J_i'|$,
\[
|J_i'\cup J(P)|\le |J_i'|+\frac{m-|J_i'|}{|\calP|}
\le(m+5q)/2.
\]
By \eqref{hc:eq:goodblocks} and \eqref{hc:eq:goodcount}, choose $j\in J(s,v)\setminus(J_i'\cup J(P))$. Let $H\in\calP\setminus\{P\}$ contain $H_{i,j}$, and choose $u'\in N_{D_i}^+(v)\cap I_{i,j}$ and $x'\in N_{D_i}^-(s)\cap O_{i,j}$. Set $u:=s_{i,j,0}$ and $x:=t_{i,j,0}$. By Lemma~\ref{hc:lem:system}(3), choose vertex-disjoint $(u,x')$- and $(u',x)$-paths $R_1,R_2$, respectively, whose union contains every $Q_e$, $e\in M_{i,j}$. Since $j\notin J_i'$,
\[
\begin{aligned}
V(H[u,x])\setminus V(R_1\cup R_2)&\subseteq Z_{i,j},\ \
V(R_1\cup R_2)\setminus V(H[u,x])\subseteq Z_{i,j}\setminus V(\calP).
\end{aligned}
\]
Let $s_H,v_H$ be the initial and terminal vertices of $H$, respectively, and set
\begin{equation}\label{eq:joined-path}
H':=H[s_H,u]\circ R_1\circ x's\circ P\circ vu'\circ R_2\circ H[x,v_H].
\end{equation}
Since $A(R_1)\cup A(R_2)\subseteq F_i\subseteq A(D_i)$ and $\{x's,vu'\}\subseteq A(D_i)$, $H'$ is an $(s_H,v_H)$-path in $D_i$ with $V(H')\setminus Z_{i,j}=(V(H)\cup V(P))\setminus Z_{i,j}$ (Figure~\ref{fig:insert}(a)).

Since $H'$ has the same ends as $H$ and $V(H[u,x])\cap(J\setminus Z_i)=\emptyset$, replacing $P,H$ by $H'$ preserves the good ends, all insert arcs and the coverage of $V(D)\setminus Z_i$. Set $\calP:=(\calP\setminus\{P,H\})\cup\{H'\}$ and $J_i':=J_i'\cup\{j\}$. Since every $H_{i,b}$ with $b\in[m]\setminus J_i'$ is disjoint from the replaced subpath and the vertex coverage changes only in $Z_{i,j}$, all the required properties are preserved. Repeat until $|\calP|=1$.

When $\calP=\{H\}$, let $s,v$ be the initial and terminal vertices of $H$, respectively. By \eqref{hc:eq:goodblocks} and \eqref{hc:eq:goodcount}, $|J(s,v)|>(m+5q)/2>5q\ge|J_i'|$. Choose $j\in J(s,v)\setminus J_i'$ and set $u:=s_{i,j,0}$ and $x:=t_{i,j,0}$. Choose $u'\in N_{D_i}^+(v)\cap I_{i,j}$ and $x'\in N_{D_i}^-(s)\cap O_{i,j}$. By Lemma~\ref{hc:lem:system}(3), choose vertex-disjoint $(u,x)$- and $(u',x')$-paths $R_1,R_2$, respectively, whose union contains every $Q_e$, $e\in M_{i,j}$. As in the preceding join, $V(R_1\cup R_2)\cap(V(H)\setminus V(H[u,x]))=\emptyset$ and $A(R_1)\cup A(R_2)\subseteq F_i$. Since $\{vu',x's\}\subseteq A(D_i)$,
\[
C^*:=H[s,u]\circ R_1\circ H[x,v]\circ vu'\circ R_2\circ x's
\]
is a cycle in $D_i$ with $V(C^*)\setminus Z_{i,j}=V(H)\setminus Z_{i,j}$ (Figure~\ref{fig:close}(b)). Since $V(D)\setminus Z_i\subseteq V(H)$ and $V(H[u,x])\cap(J\setminus Z_i)=\emptyset$, we have $V(D)\setminus Z_i\subseteq V(C^*)$ and $\{x_vy_v:v\in Z_i\}\subseteq A(C^*)$.

\begin{figure}[htbp]
\centering
\begin{tikzpicture}[
    >=Stealth,
    font=\small,
    pt/.style={circle,fill=black,inner sep=1.3pt},
    base/.style={->,blue!75!black,line width=.55pt},
    add/.style={->,red!85!black,line width=.55pt}
]

\node[pt,label=above:$u$] (u) at (0,1.8) {};
\node[pt,label=above:$x'$] (xp) at (2.7,1.8) {};
\node[pt,label=right:$s$] (s) at (2.7,.9) {};
\node[pt,label=left:$v$] (v) at (0,.9) {};
\node[pt,label=below:$u'$] (up) at (0,0) {};
\node[pt,label=below:$x$] (x) at (2.7,0) {};

\draw[base] (-.65,1.8)--(u);
\draw[base] (u)--node[above] {$R_1$} (xp);
\draw[add] (xp)--(s);
\draw[base] (s)--node[above] {$P$} (v);
\draw[add] (v)--(up);
\draw[base] (up)--node[above] {$R_2$} (x);
\draw[base] (x)--(3.35,0);

\node at (1.35,-.85) {(a)};

\begin{scope}[xshift=4.7cm]

\node[pt,label=above:$s$] (s2) at (0,1.8) {};
\node[pt,label=above:$u$] (u2) at (.8,1.8) {};
\node[pt,label=above:$x$] (x2) at (2.5,1.8) {};
\node[pt,label=above:$v$] (v2) at (3.3,1.8) {};
\node[pt,label=below:$u'$] (up2) at (2.5,0) {};
\node[pt,label=below:$x'$] (xp2) at (.8,0) {};

\draw[base] (s2)--(u2);
\draw[base] (u2)--node[above] {$R_1$} (x2);
\draw[base] (x2)--(v2);
\draw[add] (v2) to[out=-90,in=0] (up2);
\draw[base] (up2)--node[above] {$R_2$} (xp2);
\draw[add] (xp2) to[out=180,in=-90] (s2);

\node at (1.65,.9) {$C^*$};
\node at (1.65,-.85) {(b)};

\end{scope}
\end{tikzpicture}
\caption{The two pairings in Lemma~\ref{hc:lem:system}(3):
(a) joining two paths;
(b) closing a path into a cycle.}
\label{fig:insert}
\label{fig:close}
\end{figure}
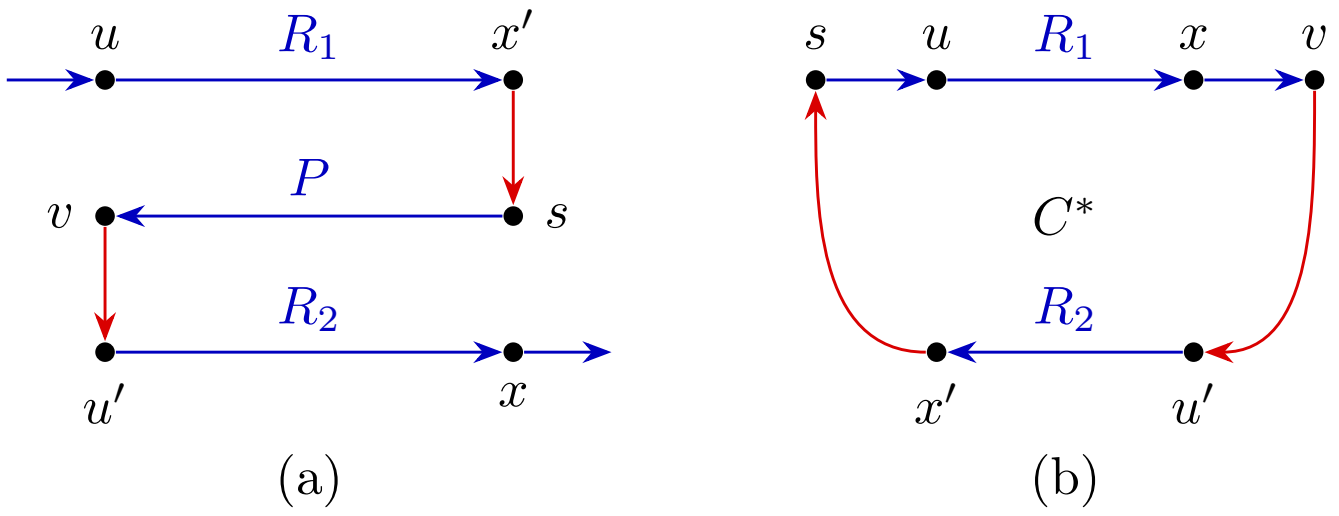

Set $Z_i':=V(D)\setminus V(C^*)\subseteq Z_i$. Let $C_i$ be the spanning subdigraph of $D$ with
\[
A(C_i):=\bigl(A(C^*)\setminus\{x_vy_v:v\in Z_i'\}\bigr)
\cup\bigcup_{v\in Z_i'}\{x_vv,vy_v\}.
\]
Since the insert arcs are pairwise vertex-disjoint, $Z_i'\cap V(C^*)=\emptyset$ and $\{x_vv,vy_v\}\subseteq F_i$ for each $v\in Z_i'$, $C_i$ is a Hamilton cycle in $D_i$. By \eqref{hc:eq:residual}, $A(C_i)\cap(\bigcup_{r<i}A(C_r)\cup\bigcup_{r>i}F_r)=\emptyset$. This completes the induction.
\end{proof}

\section*{Declaration of Generative AI Assistance}
Generative AI was used to assist in the
development and presentation of mathematical
arguments and the preparation of illustrations.
The authors have independently verified the
mathematical arguments and take full
responsibility for the contents of this paper.
\end{document}